\documentclass[a4paper,11pt]{article}
\usepackage[margin=2.2cm]{geometry}

\usepackage{amsmath,amssymb,amsthm,mathtools,mathrsfs,booktabs,longtable,array,graphicx,xcolor,listings,tikz}
\usepackage{iftex}
\ifXeTeX\DeclareFontFamily{U}{ellipseletters}{}
\DeclareFontShape{U}{ellipseletters}{m}{it}{<-> "[latinmodern-math.otf]:slant=0.20"}{}
\DeclareSymbolFont{ellipseletters}{U}{ellipseletters}{m}{it}
\Umathchardef\metricfactor=0 \symellipseletters "1D525\relax
\Umathchardef\intervalform=0 \symellipseletters "1D51E\relax
\Umathchardef\normalizedextension=0 \symellipseletters "1D508\relax
\else\newcommand{\metricfactor}{\mathfrak{h}}
\newcommand{\intervalform}{\mathfrak{a}}
\newcommand{\normalizedextension}{\mathfrak{E}}
\fi
\newcommand{\unitdisk}{\mathbb{D}}
\allowdisplaybreaks[4]
\usetikzlibrary{arrows.meta,positioning}
\usepackage[section]{placeins}
\usepackage{needspace,caption,pgfplots,etoolbox}
\pgfplotsset{compat=1.18}
\usepackage[square,numbers,sort&compress]{natbib}
\usepackage[colorlinks=true,linkcolor=blue!55!black,citecolor=blue!55!black]{hyperref}
\hypersetup{pdftitle={Hearing the Shape of an Ellipse from the First Two Eigenvalues},pdfauthor={Xiaodong Liu and Le Zhang}}
\numberwithin{equation}{section}
\numberwithin{figure}{section}
\numberwithin{table}{section}
\AtBeginDocument{\numberwithin{lstlisting}{section}}\makeatletter
\renewenvironment{proof}[1][\proofname]{\par
	\pushQED{\qed}%
	\normalfont \topsep6\p@\@plus6\p@\relax
	\trivlist
	\item[\hskip\labelsep
	\normalfont\itshape
	#1\@addpunct{.}]\ignorespaces
}{\popQED\endtrivlist\@endpefalse}
\renewcommand{\section}{\@startsection{section}{1}{\z@}%
	{-2.3ex \@plus -.3ex \@minus -.2ex}{1.3ex \@plus .15ex}%
	{\normalfont\Large\bfseries}}
\makeatother
\newtheoremstyle{kaibody}{6pt}{6pt}{\normalfont\itshape}{}{\normalfont\bfseries}{.}{.5em}{\thmname{#1}\thmnumber{ #2}\thmnote{ {\normalfont (#3)}}}
\theoremstyle{kaibody}
\newtheorem{lemma}{Lemma}[section]

\newtheorem{theorem}{Theorem}
\theoremstyle{kaibody}
\newtheorem*{remark*}{Remark}
\newcommand{\R}{\mathbb R}\newcommand{\dd}{\,\mathrm d}

\newcolumntype{P}[1]{>{\raggedright\arraybackslash}p{#1}}
\newcommand{\spec}{\operatorname{spec}}

\title{Hearing the Shape of an Ellipse from the First Two Eigenvalues}
\author{Xiaodong Liu\thanks{Corresponding author. Academy of Mathematics and Systems Science, Chinese Academy of Sciences, Beijing 100190, P.R.C. Email: \href{mailto:xdliu@amt.ac.cn}{\nolinkurl{xdliu@amt.ac.cn}}.}\and Le Zhang\thanks{ Academy of Mathematics and Systems Science, Chinese Academy of Sciences, Beijing 100190, P.R.C. Email: \href{mailto:zhangle2021@amss.ac.cn}{\nolinkurl{zhangle2021@amss.ac.cn}}.}}\date{}
\begin{document}\maketitle
	\begingroup\small
	\noindent\textbf{Abstract}\quad
	We prove that the first two Dirichlet eigenvalues of a planar ellipse determine its two semiaxes and hence the ellipse up to congruence. By scaling, it suffices to prove that the ratio of the second eigenvalue to the first decreases strictly as the axis ratio increases. A decomposition by parity under the two coordinate reflections expresses this ratio as the minimum of two real-analytic branches. Their numerators are the first Dirichlet eigenvalues of the right and upper half-ellipses, respectively, and their common denominator is the first eigenvalue of the full ellipse. Separation of variables in elliptic coordinates shows that the decreasing branch attains this minimum for every axis ratio above one, establishing the monotonicity.\par\medskip
	\noindent\textbf{Keywords}\quad Inverse spectral problem, Dirichlet Laplacian, planar ellipses, eigenvalue ratios, elliptic coordinates.\par
	\noindent\textbf{AMS subject classifications:} 35R30, 35P15, 58J50.\par
	\endgroup\medskip
	
	\section{Introduction}
	\subsection{Background}
	We begin by relating the observed frequencies to the eigenvalues of the Dirichlet Laplacian.
	Let $\varOmega\subset\R^2$ be a bounded domain occupied by a homogeneous membrane with fixed boundary. In the linear model of small-amplitude vibrations, its displacement $v(t,x)$ satisfies
	\[
	\partial_t^2v=c_w^2\Delta_x v\quad\text{in }\varOmega,\qquad v=0\quad\text{on }\partial\varOmega.
	\]
	Here $t$ denotes time, $x\in\varOmega$ is the spatial variable, and $c_w>0$ is the wave speed determined by the tension and surface density.
	The spatial profile of a standing wave of the form $v(t,x)=\cos(\omega t)u(x)$ with angular frequency $\omega>0$ satisfies
	\[
	-\Delta_x u=\lambda u\quad\text{in }\varOmega,\qquad u=0\quad\text{on }\partial\varOmega,\qquad \omega=c_w\sqrt\lambda.
	\]
	For every bounded domain $\varOmega$, let $\lambda_j(\varOmega)$ denote the $j$th Dirichlet eigenvalue of $-\Delta$ on $\varOmega$, listed in nondecreasing order and repeated according to multiplicity. For a fixed domain, we write $\lambda_j\coloneqq\lambda_j(\varOmega)$.
	Thus the frequencies determine the Dirichlet eigenvalues when $c_w$ is known, while the ratios $\omega_i^2/\omega_j^2$ determine the eigenvalue ratios $\lambda_i/\lambda_j$ independently of $c_w$. Kac~\cite{Kac} asked whether the full sequence of frequencies determines the shape of the membrane.
	
	\subsection{Related work}\label{sec:related}
	The inverse spectral problem asks to what extent the Dirichlet spectrum determines a bounded planar domain. Write $\#E$ for the cardinality of a set $E$, $|\varOmega|$ for the area of a domain, and $f(L)\sim g(L)$ if $\lim_{L\to\infty}f(L)/g(L)=1$. For a smooth bounded planar domain, define the counting function
	\[
	N_\varOmega(L)\coloneqq \#\{j\in\{1,2,\ldots\}:\lambda_j(\varOmega)\le L\}\quad(L>0).
	\]
	Weyl's law~\cite{Weyl} states that $N_\varOmega(L)\sim|\varOmega|L/(4\pi)$ as $L\to\infty$, so the Dirichlet spectrum determines the area. Spectral uniqueness nevertheless fails in general. Milnor constructed nonisometric isospectral flat tori of dimension sixteen~\cite{Milnor}. Sunada developed a construction of isospectral coverings~\cite{Sunada}. In the plane, Gordon, Webb, and Wolpert~\cite{GWW} constructed noncongruent concave polygons with identical Dirichlet spectra.
	
	It remains a longstanding open problem whether the Dirichlet spectrum determines a planar domain up to congruence within the class of convex polygons or that of smooth bounded domains.
	Within restricted classes, the full spectrum often determines the domain. 
	For triangles, spectral determination was first proved by Durso~\cite{Durso}. Grieser and Maronna~\cite{GrieserMaronna} later gave a proof that recovers the triangle from its area, its perimeter, and the sum of the reciprocals of its interior angles. Determination results are also known for several special classes of quadrilaterals, including parallelograms~\cite{LuRowlett} and non-obtuse trapezoids~\cite{HezariLuRowlett}. For partial spectral data, Gong, Liu, and Wang~\cite{GongLiuWang} exhibited two noncongruent quadrilaterals with infinitely many common Dirichlet eigenvalues.
	For ellipses, Hezari and Zelditch~\cite{HZ2012} proved smooth infinitesimal spectral rigidity under deformations preserving the symmetries of the ellipse, and later proved spectral determination for ellipses of sufficiently small eccentricity among all smooth planar domains~\cite{HZ2022}. Under regularity and proximity assumptions on the comparison domain, Koval~\cite{Koval} established local spectral uniqueness for ellipses of almost every eccentricity. For related results on symmetric domains, see De Simoi, Kaloshin, and Wei~\cite{DeSimoiKaloshinWei} on dynamical spectral rigidity near the circle and Zelditch~\cite{Zelditch} on spectral determination within certain classes of analytic domains.
	
	A sharper question is whether finitely many eigenvalues suffice within a prescribed family. For disks, the dependence of the fundamental frequency on the radius in Euler's analysis of the circular membrane~\cite{Euler} implies that the first Dirichlet eigenvalue uniquely determines the radius. By scaling, the same conclusion holds for balls in any fixed dimension.
	
	For triangles, Chang and DeTurck~\cite{ChangDeTurck} proved that a finite initial segment of the Dirichlet spectrum determines the triangle up to congruence. The required length can be chosen as a function of the first two eigenvalues. Antunes and Freitas~\cite{AntunesFreitas} gave numerical evidence for the conjecture that the first three eigenvalues suffice, a question also discussed by Laugesen and Siudeja~\cite{LaugesenSiudeja}. Gong, Liu, and Wang~\cite{GongLiuWang} used finitely many eigenvalues to implement the reconstruction of Grieser and Maronna~\cite{GrieserMaronna} numerically. The choice of eigenvalues matters. G\'omez-Serrano and Orriols~\cite{GomezOrriols} constructed two noncongruent triangles with the same first, second, and fourth eigenvalues.
	
	For ellipses, the preceding results leave open whether the full spectrum is necessary. We prove that it is not: within the class of planar ellipses, the first two Dirichlet eigenvalues already determine the ordered semiaxes. Uniform scaling preserves the ratio of the second eigenvalue to the first, so we fix the minor semiaxis at one and reduce the problem to proving that this ratio decreases strictly as the major semiaxis increases. A parity decomposition expresses the ratio as the minimum of two analytic branches. Their numerators are the first Dirichlet eigenvalues of the right and upper half-ellipses, respectively, and their common denominator is the first eigenvalue of the full ellipse. Separation of variables in elliptic coordinates shows that beyond the disk the right half-ellipse branch has negative derivative and the upper half-ellipse branch has positive derivative. The branches agree at the disk, so their minimum always equals the strictly decreasing right half-ellipse branch. The eigenvalue ratio thus determines the axis ratio, and the first eigenvalue fixes the scale. Together they uniquely determine both semiaxes.
	
	\subsection{Normalization and main result}\label{sec:normalization}
	Let $\mathcal P\coloneqq\{(a,b)\in\mathbb R^2:a\ge b>0\}$. For $(a,b)\in\mathcal P$ define
	\[
	\mathcal E_{a,b}\coloneqq \{(x,y)\in\mathbb R^2:x^2/a^2+y^2/b^2<1\},\qquad
	\varLambda_j(a,b)\coloneqq \lambda_j(\mathcal E_{a,b}).
	\]
	For every $r>0$ write $\varOmega_r\coloneqq \{(x,y):x^2/r^2+y^2<1\}$. For $r\ge1$ this is $\mathcal E_{r,1}$, and we put
	\[
	R(r)\coloneqq \lambda_2(\varOmega_r)/\lambda_1(\varOmega_r).
	\]
	For $k=0,1$, let $J_k$ denote the Bessel function of the first kind of order $k$ and $j_{k,1}$ its first positive zero~\cite{NIST}. Set $R_*\coloneqq j_{1,1}^2/j_{0,1}^2$.
	
	Set $r\coloneqq a/b$. Then $\mathcal E_{a,b}=b\varOmega_r$. Given a Dirichlet eigenfunction $u$ on $\mathcal E_{a,b}$ with eigenvalue $\lambda$, set $v(x,y)\coloneqq u(bx,by)$. The chain rule gives
	\[
	-\Delta_{x,y}v=b^2(-\Delta_{x,y}u)(bx,by)=b^2\lambda v
	\quad\text{in }\varOmega_r,\qquad v=0\quad\text{on }\partial\varOmega_r.
	\]
	The inverse substitution sends $v$ back to $u$. This linear bijection of eigenspaces preserves multiplicities, and the factor $b^2>0$ preserves the ordering of the eigenvalues. Consequently,
	\begin{equation}\label{eq:scaling}
		\varLambda_j(a,b)=b^{-2}\lambda_j(\varOmega_{a/b}),\qquad
		\frac{\varLambda_2(a,b)}{\varLambda_1(a,b)}=R(a/b).
	\end{equation}
	The scaling law also shows that injectivity of $R$ is necessary: if $R(r_1)=R(r_2)$ for distinct $r_1,r_2\ge1$, set $b_k\coloneqq\sqrt{\lambda_1(\varOmega_{r_k})}$ for $k=1,2$. Then \eqref{eq:scaling} gives two ellipses $b_k\varOmega_{r_k}$ with the same first eigenvalue $1$ and the same second eigenvalue $R(r_1)$, but different axis ratios. To prove Theorem~\ref{th:summary} it therefore suffices to establish the following lemma.
	
	\begin{lemma}\label{lem:ratio}
		The function $R$ is continuous on $[1,\infty)$ and real analytic on $(1,\infty)$, with $R'(r)<0$ for $r>1$; consequently $R$ is strictly decreasing on $[1,\infty)$. At the disk, $R(1)=R_*$.
	\end{lemma}
	
	Together with the scaling law \eqref{eq:scaling}, Lemma~\ref{lem:ratio} gives the following uniqueness result.
	
	\begin{theorem}\label{th:summary}
		The first two Dirichlet eigenvalues of a planar ellipse uniquely determine its ordered semiaxes $a\ge b>0$, and hence the ellipse up to congruence.
	\end{theorem}
	\begin{proof}
		Suppose two ellipses with ordered semiaxes $(a_1,b_1)$ and $(a_2,b_2)$ have the same first two eigenvalues $L_1,L_2$. By \eqref{eq:scaling},
		\[
		R(a_1/b_1)=L_2/L_1=R(a_2/b_2).
		\]
		By the strict decrease in Lemma~\ref{lem:ratio}, $a_1/b_1=a_2/b_2$. Write $r\coloneqq a_1/b_1$ for the common ratio. Then \eqref{eq:scaling} gives $b_1^2=b_2^2=\lambda_1(\varOmega_r)/L_1$. Positivity yields $b_1=b_2$ and hence $a_1=a_2$.
	\end{proof}
	
	\begin{remark*}
		Given the first two Dirichlet eigenvalues $L_1,L_2$ of a planar ellipse, set $r\coloneqq R^{-1}(L_2/L_1)$. The ordered semiaxes of the ellipse are then given by
		\[
		a=r\sqrt{\frac{\lambda_1(\varOmega_r)}{L_1}},\qquad b=\sqrt{\frac{\lambda_1(\varOmega_r)}{L_1}}.
		\]
		For the disk, $L_2/L_1=R_*$ gives $r=1$ and hence $a=b$.
	\end{remark*}
	
	The inverse problem is thus reduced to proving the strict monotonicity of $R(r)$ in Lemma~\ref{lem:ratio}.
	
	\subsection{Outline of the proof}
	
	The proof has three inputs. Section~\ref{sec:fixed-disk} transfers the problem to an anisotropic operator $A_\tau$ on the fixed unit disk and, by a parity decomposition, writes $R=\min\{X,Y\}$ with $X,Y$ real analytic; it also states the comparison $E_2'/E_2<E_1'/E_1<E_3'/E_3$ (Lemma~\ref{lem:log-derivative-order}) and records $X(1)=Y(1)=R_*$ (Lemma~\ref{lem:circle-endpoint}). Section~\ref{sec:separation} combines these facts to show $R=X$ and hence $R'<0$. The analytic core is in Appendix~\ref{sec:separated-estimates}: separation of variables in elliptic coordinates reduces the derivative comparison to an inequality between angular moments, proved via a Rellich identity, the Hellmann--Feynman formula, Wronskians, and a strict Chebyshev-type covariance inequality. Appendix~\ref{sec:intermediate} contains the operator-theoretic proofs, and Appendix~\ref{sec:literature} collects the auxiliary results quoted from the literature, which are used throughout Appendices~\ref{sec:intermediate} and~\ref{sec:separated-estimates}.

	\section{Parity decomposition and analytic branches of the spectral ratio}\label{sec:fixed-disk}
	Our goal is to prove that $R(r)=\lambda_2(\varOmega_r)/\lambda_1(\varOmega_r)$ is strictly decreasing on $[1,\infty)$. As $r$ varies, the domain $\varOmega_r$ changes, and thus so do its first two Dirichlet eigenvalues. We seek a unitary transformation of $-\Delta_{x,y}$ that expresses $R(r)$ as the ratio of the second eigenvalue to the first for an operator on the fixed unit disk.
	
	Throughout the paper, $\unitdisk\coloneqq\varOmega_1$ is the unit disk with coordinates $(\xi,\eta)$, and $\tau\coloneqq r^{-2}$. For an operator $T$, we denote its spectrum by $\spec(T)$. For $\tau>0$, define the operator $A_\tau$ on $L^2(\unitdisk)$ by
	\[
	A_\tau v\coloneqq-\tau\partial_\xi^2v-\partial_\eta^2v,\qquad
	\mathcal D(A_\tau)\coloneqq H^1_0(\unitdisk)\cap H^2(\unitdisk).
	\]
	The proofs of Lemmas~\ref{lem:ellipse-disk}--\ref{lem:form} and~\ref{lem:circle-endpoint} are given in Appendix~\ref{sec:intermediate}. The proof of Lemma~\ref{lem:log-derivative-order}, together with the two intermediate lemmas, is given in Appendix~\ref{sec:separated-estimates}.
	
	\begin{lemma}\label{lem:ellipse-disk}
		Let $r>0$ and let $-\Delta_{x,y}$ be the Dirichlet Laplacian on $\varOmega_r$ with domain $\mathcal D(-\Delta_{x,y})\coloneqq H^1_0(\varOmega_r)\cap H^2(\varOmega_r)$. Then
		\begin{equation}
			\spec(-\Delta_{x,y})=\spec(A_\tau).\label{eq:ellipse-disk-spectrum}
		\end{equation}
		For the first two eigenvalues this gives
		\[
		\lambda_1(\varOmega_r)=\widehat{\lambda}_1(A_\tau),\qquad
		\lambda_2(\varOmega_r)=\widehat{\lambda}_2(A_\tau).
		\]
		Here $\widehat{\lambda}_k(A_\tau)$ denotes the $k$th eigenvalue of $A_\tau$ on $\unitdisk$, with eigenvalues listed in nondecreasing order and counted with multiplicity.
	\end{lemma}
	
	It now suffices to study the first two eigenvalues of $A_\tau$, since
	\[
	R(r)=\frac{\lambda_2(\varOmega_r)}{\lambda_1(\varOmega_r)}
	=\frac{\widehat{\lambda}_2(A_\tau)}{\widehat{\lambda}_1(A_\tau)},\qquad r\ge1.
	\]
	On its fixed domain, $A_\tau$ depends affinely on $\tau$ and hence analytically on $r>0$. To obtain a more explicit expression for $R(r)$, we follow Damascelli's reflection argument~\cite{Damascelli} and decompose $A_\tau$ according to parity in each variable.
	
	Use the coordinate reflections $\iota_1(x,y)\coloneqq(-x,y)$ and $\iota_2(x,y)\coloneqq(x,-y)$ on the ellipse and on the disk. On the disk define the reflection operators $\mathscr S_j$ and the sign pairs in $\mathcal I\coloneqq\{\epsilon_i:i=1,2,3,4\}$ by
	\begin{equation}\label{eq:reflections-signs}
		\begin{gathered}
			\mathscr S_j v\coloneqq v\circ\iota_j,\qquad j=1,2,\\
			\epsilon_1\coloneqq(1,1),\quad \epsilon_2\coloneqq(-1,1),\quad
			\epsilon_3\coloneqq(1,-1),\quad \epsilon_4\coloneqq(-1,-1).
		\end{gathered}
	\end{equation}
	For each $\epsilon=(s_1,s_2)\in\mathcal I$, set
	\begin{equation}\label{eq:parity-classes}
		\mathcal H_\epsilon\coloneqq\{u\in L^2(\unitdisk):\mathscr S_j u=s_j u,\ j=1,2\},
		\qquad V_\epsilon\coloneqq H^1_0(\unitdisk)\cap\mathcal H_\epsilon .
	\end{equation}
	Define the restriction of $A_\tau$ to $\mathcal H_\epsilon$ by
	\begin{equation}\label{eq:disk-operators}
		A_{\tau,\epsilon}\coloneqq A_\tau|_{\mathcal D(A_{\tau,\epsilon})},\qquad
		\mathcal D(A_{\tau,\epsilon})\coloneqq\mathcal D(A_\tau)\cap\mathcal H_\epsilon.
	\end{equation}
	For each $\epsilon\in\mathcal I$, let $\widetilde{\lambda}_k(A_{\tau,\epsilon})$ denote the $k$th eigenvalue of $A_{\tau,\epsilon}$ on $\mathcal H_\epsilon$, in nondecreasing order and counted with multiplicity.
	
	\begin{lemma}\label{lem:direct-spectrum}
		For every $\tau>0$, the operator domain and the operator decompose as
		\begin{align}
			H^1_0(\unitdisk)\cap H^2(\unitdisk)
			&=\bigoplus_{\epsilon\in\mathcal I}\bigl(V_\epsilon\cap H^2(\unitdisk)\bigr),
			\label{eq:parity-domain-sum}\\
			A_\tau&=\bigoplus_{\epsilon\in\mathcal I}A_{\tau,\epsilon}.
			\label{eq:direct-block}
		\end{align}
		In particular,
		\begin{equation}\label{eq:parity-spectral-union}
			\spec(A_\tau)=\bigcup_{\epsilon\in\mathcal I}\spec(A_{\tau,\epsilon}).
		\end{equation}
	\end{lemma}
	
	By \eqref{eq:ellipse-disk-spectrum} and \eqref{eq:parity-spectral-union}, the four spectra together give the Dirichlet spectrum of $\varOmega_r$. To express $R(r)$ in terms of ground states, we must identify the parity classes that contribute $\widehat{\lambda}_1(A_\tau)$ and $\widehat{\lambda}_2(A_\tau)$. Following Damascelli~\cite{Damascelli}, we use odd reflection to relate the relevant classes to the first Dirichlet eigenvalues of the right and upper half-ellipses.
	
	For $r>0$, write $G_1(r)\coloneqq\varOmega_r$ for the full ellipse and set
	\[
	G_2(r)\coloneqq\varOmega_r\cap\{x>0\},\qquad
	G_3(r)\coloneqq\varOmega_r\cap\{y>0\}.
	\]
	With the Dirichlet condition on the entire boundary of each domain, write
	\begin{equation}\label{eq:ellipse-ground-states}
		E_1(r)\coloneqq\lambda_1(G_1(r)),\quad E_2(r)\coloneqq\lambda_1(G_2(r)),\quad E_3(r)\coloneqq\lambda_1(G_3(r)).
	\end{equation}
	
	\begin{lemma}\label{lem:parity}
		For every $r>0$, the lowest eigenvalues in the first three parity classes satisfy
		\begin{equation}\label{eq:parity-ground-states}
			\widetilde{\lambda}_1(A_{\tau,\epsilon_i})=E_i(r),\qquad i=1,2,3.
		\end{equation}
		The first eigenvalue of $A_\tau$ satisfies
		\begin{equation}\label{eq:parity-first}
			\widehat{\lambda}_1(A_\tau)=\widetilde{\lambda}_1(A_{\tau,\epsilon_1})=E_1(r).
		\end{equation}
		The second eigenvalue of $A_\tau$ satisfies
		\begin{align}
			\widehat{\lambda}_2(A_\tau)
			&=\min\{\widetilde{\lambda}_1(A_{\tau,\epsilon_2}),
			\widetilde{\lambda}_1(A_{\tau,\epsilon_3})\}
			=\min\{E_2(r),E_3(r)\}.\label{eq:parity-second}
		\end{align}
	\end{lemma}
	
	For $r>0$, define the ratios for the right and upper half-ellipses by
	\[
	X(r)\coloneqq\frac{E_2(r)}{E_1(r)},\qquad
	Y(r)\coloneqq\frac{E_3(r)}{E_1(r)}.
	\]
	For $r\ge1$, Lemma~\ref{lem:ellipse-disk} gives $R(r)=\widehat{\lambda}_2(A_\tau)/\widehat{\lambda}_1(A_\tau)$. Since $E_1(r)>0$, dividing \eqref{eq:parity-second} by \eqref{eq:parity-first} yields
	\begin{equation}\label{eq:ratio-minimum}
		R(r)=\min\{X(r),Y(r)\},\qquad r\ge1.
	\end{equation}
	
	To study the dependence of the two branches in \eqref{eq:ratio-minimum} on $r$, we return to the operators on the fixed disk. For $i=1,2,3$, set
	\begin{equation}\label{eq:parity-ground-value}
		F_i(\tau)\coloneqq\widetilde{\lambda}_1(A_{\tau,\epsilon_i}),\qquad \tau>0 .
	\end{equation}
	Since $\tau=r^{-2}$, \eqref{eq:parity-ground-states} gives
	\begin{equation}\label{eq:three-branches}
		E_i(r)=F_i(r^{-2}),\qquad i=1,2,3.
	\end{equation}
	Since $E_1(r)>0$, it suffices to establish the real analyticity of each $F_i$ on $(0,\infty)$.
	
	\begin{lemma}\label{lem:form}
		The functions $E_1,E_2,E_3$ and the ratios $X,Y$ are real analytic on $(0,\infty)$.
	\end{lemma}
	
	By Lemma~\ref{lem:form}, both branches in \eqref{eq:ratio-minimum} are differentiable. To compare their derivatives, we will use the following spectral gap in the proof of Lemma~\ref{lem:moment-order}. By Lemma~\ref{lem:ellipse-disk} and the simplicity of the principal Dirichlet eigenvalue of $A_\tau$~\cite{Evans}, $\widehat{\lambda}_1(A_\tau)<\widehat{\lambda}_2(A_\tau)$. Equations~\eqref{eq:parity-first} and~\eqref{eq:parity-second} therefore imply
	\begin{equation}\label{eq:half-ellipse-gap}
		E_j(r)\ge\widehat{\lambda}_2(A_\tau)>E_1(r),\qquad j=2,3.
	\end{equation}
	Since $X(r)=E_2(r)/E_1(r)$ and $Y(r)=E_3(r)/E_1(r)$, the signs of $X'(r)$ and $Y'(r)$ for $r>1$ follow from the next comparison of logarithmic derivatives.
	
	\begin{lemma}\label{lem:log-derivative-order}
		For every $r>1$,
		\[
		\frac{E_2'(r)}{E_2(r)}<\frac{E_1'(r)}{E_1(r)}<\frac{E_3'(r)}{E_3(r)}.
		\]
	\end{lemma}
	
	To identify the branch that realizes the minimum in \eqref{eq:ratio-minimum}, we combine Lemma~\ref{lem:log-derivative-order} with the values of $X$ and $Y$ at $r=1$. The two half-disks are congruent, so $X(1)=Y(1)$. The next lemma gives their common value and establishes continuity of $R$ at the disk.
	\begin{lemma}\label{lem:circle-endpoint}
		With $R_*$ as in Section~\ref{sec:normalization}, $R\in C([1,\infty))$ and
		\begin{equation}\label{eq:circle-value}
			X(1)=Y(1)=R(1)=R_*.
		\end{equation}
	\end{lemma}
	
	\section{Proof of Lemma~\ref*{lem:ratio}}\label{sec:separation}
	Combining the results of Section~\ref{sec:fixed-disk}, we can now prove Lemma~\ref{lem:ratio}, which completes the proof of Theorem~\ref{th:summary} and resolves the inverse problem for planar ellipses.
	
	\begin{proof}[Proof of Lemma~\ref{lem:ratio}]
		For $r>1$, Lemma~\ref{lem:form} and the quotient rule give
		\begin{align*}
			X'(r)
			&=\frac{E_2'(r)E_1(r)-E_2(r)E_1'(r)}{E_1(r)^2}\\
			&=\frac{E_2(r)}{E_1(r)}
			\left(\frac{E_2'(r)}{E_2(r)}-\frac{E_1'(r)}{E_1(r)}\right)
			=X(r)\left(\frac{E_2'(r)}{E_2(r)}-\frac{E_1'(r)}{E_1(r)}\right),\\[3pt]
			Y'(r)
			&=\frac{E_3'(r)E_1(r)-E_3(r)E_1'(r)}{E_1(r)^2}\\
			&=\frac{E_3(r)}{E_1(r)}
			\left(\frac{E_3'(r)}{E_3(r)}-\frac{E_1'(r)}{E_1(r)}\right)
			=Y(r)\left(\frac{E_3'(r)}{E_3(r)}-\frac{E_1'(r)}{E_1(r)}\right).
		\end{align*}
		Since $X(r),Y(r)>0$, Lemma~\ref{lem:log-derivative-order} yields $X'(r)<0$ and $Y'(r)>0$ for $r>1$. By continuity at $r=1$ and the identity \eqref{eq:disk-branch-value} in the proof of Lemma~\ref{lem:circle-endpoint},
		\[
		X(r)\le X(1)=Y(1)\le Y(r),\qquad r\ge1,
		\]
		with both inequalities strict for $r>1$. By \eqref{eq:ratio-minimum}, $R(r)=X(r)$ for all $r\ge1$. Lemma~\ref{lem:circle-endpoint} gives continuity on $[1,\infty)$ and the value $R(1)=R_*$ in \eqref{eq:circle-value}. By Lemma~\ref{lem:form}, $R$ is real analytic on $(1,\infty)$, where $R'(r)=X'(r)<0$. Thus $R$ is strictly decreasing on $[1,\infty)$.
	\end{proof}
	
	\appendix
	\newcommand{\paperappendix}[1]{%
		\refstepcounter{section}%
		\section*{Appendix~\thesection\quad #1}}
	\paperappendix{Proofs of Lemmas~\ref*{lem:ellipse-disk}--\ref*{lem:form} and~\ref*{lem:circle-endpoint}}\label{sec:intermediate}
	
	\begin{proof}[Proof of Lemma~\ref{lem:ellipse-disk}]
		Define $\mathcal U_r:L^2(\varOmega_r)\to L^2(\unitdisk)$ by
		\begin{equation}\label{eq:unitary-horizontal-stretch}
			(\mathcal U_r u)(\xi,\eta)\coloneqq r^{1/2}u(r\xi,\eta).
		\end{equation}
		The change of variables $(x,y)=(r\xi,\eta)$ gives
		\[
		\|\mathcal U_r u\|_{L^2(\unitdisk)}^2
		=\int_{\unitdisk}r|u(r\xi,\eta)|^2\,d\xi\,d\eta
		=\int_{\varOmega_r}|u(x,y)|^2\,dx\,dy .
		\]
		The inverse is $(\mathcal U_r^{-1}v)(x,y)=r^{-1/2}v(x/r,y)$, so $\mathcal U_r$ is unitary. The stretch and its inverse preserve $H^2$ regularity and carry each boundary onto the other, preserving the zero Dirichlet trace. For $u\in\mathcal D(-\Delta_{x,y})$ the chain rule gives
		\[
		\partial_\xi^2(\mathcal U_r u)=r^2\mathcal U_r(\partial_x^2u),
		\qquad \partial_\eta^2(\mathcal U_r u)=\mathcal U_r(\partial_y^2u).
		\]
		Since $\tau r^2=1$, it follows that
		\begin{equation}\label{eq:intertwine}
			\mathcal D(A_\tau)=\mathcal U_r\mathcal D(-\Delta_{x,y}),\qquad
			A_\tau=\mathcal U_r(-\Delta_{x,y})\mathcal U_r^{-1}.
		\end{equation}
		Unitary equivalence preserves the spectrum~\cite{Teschl} and carries each eigenspace onto the eigenspace at the same eigenvalue, so that \eqref{eq:ellipse-disk-spectrum} holds. The multiplicities therefore agree. Listing the eigenvalues in nondecreasing order gives $\lambda_k(\varOmega_r)=\widehat{\lambda}_k(A_\tau)$ for every $k\ge1$, in particular for $k=1,2$.
	\end{proof}
	
	\begin{proof}[Proof of Lemma~\ref{lem:direct-spectrum}]
		For $\epsilon=(s_1,s_2)\in\mathcal I$, define
		\[
		P_\epsilon\coloneqq\tfrac14(I+s_1\mathscr S_1)(I+s_2\mathscr S_2).
		\]
		The factors $\tfrac12(I+s_j\mathscr S_j)$ are commuting orthogonal projections onto the respective $s_j$-eigenspaces of the reflections. Their product $P_\epsilon$ therefore projects orthogonally onto $\mathcal H_\epsilon$ in \eqref{eq:parity-classes}. For $\phi\in C_c^\infty(\unitdisk)$, expanding the product and summing over the four sign pairs cancels all terms containing a reflection. Hence
		\[
		\sum_{\epsilon\in\mathcal I}(P_\epsilon\phi)(p)=\phi(p)
		\qquad\text{for every }p\in\unitdisk.
		\]
		For $u\in H^1_0(\unitdisk)$, choose $\phi_n\in C_c^\infty(\unitdisk)$ converging to $u$ in $H^1(\unitdisk)$~\cite{Evans}. Each reflection is an isometry in the $H^1$ norm, so each $P_\epsilon$ is bounded in that norm. Passing to the limit in the finite sum gives $u=\sum_{\epsilon\in\mathcal I}P_\epsilon u$ in $H^1_0(\unitdisk)$. If $u$ also belongs to $H^2(\unitdisk)$, so does each $P_\epsilon u$, since the reflections preserve $H^2(\unitdisk)$. Thus the identity holds in $\mathcal D(A_\tau)=H^1_0(\unitdisk)\cap H^2(\unitdisk)$, with $P_\epsilon u\in\mathcal D(A_{\tau,\epsilon})$.
		
		To see uniqueness, write $u=\sum_{\delta\in\mathcal I}v_\delta$ with $v_\delta\in\mathcal D(A_{\tau,\delta})$. If $\delta=(t_1,t_2)$, then $\mathscr S_jv_\delta=t_jv_\delta$, so
		\[
		P_\epsilon v_\delta=\tfrac14(1+s_1t_1)(1+s_2t_2)v_\delta
		=\begin{cases}
			v_\delta,&\delta=\epsilon,\\
			0,&\delta\ne\epsilon.
		\end{cases}
		\]
		Applying $P_\epsilon$ to the sum therefore gives $v_\epsilon=P_\epsilon u$ for each $\epsilon$. This proves the domain decomposition \eqref{eq:parity-domain-sum}.
		
		By \eqref{eq:parity-domain-sum}, the finite orthogonal sum of the parity spaces contains the dense domain $\mathcal D(A_\tau)$. Since the sum is closed, it equals $L^2(\unitdisk)$. For $u\in\mathcal D(A_\tau)$, each $P_\epsilon u$ belongs to $\mathcal D(A_{\tau,\epsilon})$, and the pure second derivatives in $A_\tau$ preserve its parity. Thus
		\[
		A_\tau u
		=A_\tau\!\left(\sum_{\epsilon\in\mathcal I}P_\epsilon u\right)
		=\sum_{\epsilon\in\mathcal I}A_\tau P_\epsilon u
		=\sum_{\epsilon\in\mathcal I}A_{\tau,\epsilon}P_\epsilon u .
		\]
		This proves \eqref{eq:direct-block}. By \eqref{eq:intertwine}, $A_\tau$ is self-adjoint with compact resolvent~\cite{Evans,Teschl}. Each $P_\epsilon$ preserves the domain and commutes with $A_\tau$ there, so its range reduces $A_\tau$. The restrictions are therefore self-adjoint and have compact resolvent~\cite{Teschl}. Lemma~\ref{lem:teschl-sum} now gives \eqref{eq:parity-spectral-union}.
	\end{proof}
	
	\begin{proof}[Proof of Lemma~\ref{lem:parity}]
		\hypertarget{proof:parity}{}Taking the minimum in \eqref{eq:parity-spectral-union} gives
		\[
		\widehat{\lambda}_1(A_\tau)
		=\min_{1\le i\le4}\widetilde{\lambda}_1(A_{\tau,\epsilon_i}).
		\]
		For distinct sign pairs $\epsilon=(s_1,s_2)$ and $\delta=(t_1,t_2)$, choose $j$ with $s_jt_j=-1$. If $h_\epsilon\in\mathcal H_\epsilon$ and $h_\delta\in\mathcal H_\delta$, unitarity of $\mathscr S_j$ gives
		\[
		\langle h_\epsilon,h_\delta\rangle=\langle\mathscr S_j h_\epsilon,\mathscr S_j h_\delta\rangle
		=s_jt_j\langle h_\epsilon,h_\delta\rangle=-\langle h_\epsilon,h_\delta\rangle.
		\]
		Thus $\mathcal H_\epsilon\perp\mathcal H_\delta$ whenever $\epsilon\ne\delta$.
		
		Let $\zeta_1$ be the positive normalized Dirichlet ground state on $\varOmega_r$. The principal Dirichlet eigenspace on a bounded domain is one-dimensional~\cite{Evans}. By Lemma~\ref{lem:ground-reflection}, $\zeta_1$ is even in both coordinates. Since the unitary stretch of Lemma~\ref{lem:ellipse-disk} satisfies $\mathscr S_j\mathcal U_r\zeta_1=\mathcal U_r(\zeta_1\circ\iota_j)$ for $j=1,2$, the first eigenspace on the disk is
		\[
		\ker\bigl(A_\tau-\widehat{\lambda}_1(A_\tau)I\bigr)
		=\operatorname{span}\{\mathcal U_r \zeta_1\}\subset\mathcal H_{\epsilon_1}.
		\]
		If the minimum were also attained in $\mathcal H_{\epsilon_i}$ for some $i\in\{2,3,4\}$, a nonzero eigenfunction in that class would belong to this one-dimensional eigenspace and would also be orthogonal to it, a contradiction. Thus $\widehat{\lambda}_1(A_\tau)=\widetilde{\lambda}_1(A_{\tau,\epsilon_1})$. By Lemma~\ref{lem:ellipse-disk} and \eqref{eq:ellipse-ground-states}, this eigenvalue is $E_1(r)$, proving \eqref{eq:parity-first} and the case $i=1$ of \eqref{eq:parity-ground-states}.
		
		By \eqref{eq:direct-block}, each eigenspace is the orthogonal sum of the corresponding eigenspaces of the four restrictions, so their multiplicities add. Removing the simple first eigenvalue from the $\epsilon_1$ sequence and comparing the lowest remaining entries gives
		\[
		\widehat{\lambda}_2(A_\tau)
		=\min\{\widetilde{\lambda}_2(A_{\tau,\epsilon_1}),
		\widetilde{\lambda}_1(A_{\tau,\epsilon_2}),
		\widetilde{\lambda}_1(A_{\tau,\epsilon_3}),
		\widetilde{\lambda}_1(A_{\tau,\epsilon_4})\}.
		\]
		Since the ellipse is convex and symmetric about both axes, Damascelli's theorem~\cite{Damascelli} gives a basis of its second eigenspace consisting of eigenfunctions that are odd in one coordinate and even in the other. The unitary stretch preserves parity, so the second eigenspace of $A_\tau$ has a basis in $\mathcal H_{\epsilon_2}\cup\mathcal H_{\epsilon_3}$. If the minimum were attained in $\mathcal H_{\epsilon_1}$, the corresponding nonzero eigenfunction would both belong to the second eigenspace and be orthogonal to every vector in its basis, a contradiction. The same argument excludes $\mathcal H_{\epsilon_4}$. Thus
		\begin{equation}\label{eq:mixed-second-minimum}
			\widehat{\lambda}_2(A_\tau)=
			\min\{\widetilde{\lambda}_1(A_{\tau,\epsilon_2}),
			\widetilde{\lambda}_1(A_{\tau,\epsilon_3})\}.
		\end{equation}
		
		Consider first $\epsilon_2=(-1,1)$. Let $\zeta_2$ be the positive normalized ground state on the right half-ellipse $G_2(r)$, so that
		\[
		-\Delta_{x,y}\zeta_2=E_2(r)\zeta_2\quad\text{in }G_2(r),\qquad
		\zeta_2=0\quad\text{on }\partial G_2(r),\qquad \|\zeta_2\|_{L^2(G_2(r))}=1.
		\]
		Since $G_2(r)$ is symmetric about $y=0$, Lemma~\ref{lem:ground-reflection} implies that $\zeta_2$ is even in $y$. Its normalized odd extension across $x=0$ is
		\[
		\zeta_2^{\mathrm{odd}}(x,y)\coloneqq\frac{1}{\sqrt{2}}
		\begin{cases}
			\zeta_2(x,y),  &(x,y)\in G_2(r),\\
			0,         &x=0,\ |y|<1,\\
			-\zeta_2(-x,y),&(-x,y)\in G_2(r).
		\end{cases}
		\]
		Transfer this extension to the disk by setting
		\[
		v_2(\xi,\eta)\coloneqq(\mathcal U_r\zeta_2^{\mathrm{odd}})(\xi,\eta)
		=\sqrt r\,\zeta_2^{\mathrm{odd}}(r\xi,\eta).
		\]
		The function $v_2$ is odd in $\xi$ and even in $\eta$. The change of variables $x=r\xi$, $y=\eta$ and the normalization of the odd extension give
		\[
		\begin{aligned}
			\|v_2\|_{L^2(\unitdisk)}^2
			&=\int_{\unitdisk}r\,|\zeta_2^{\mathrm{odd}}(r\xi,\eta)|^2\,\dd\xi\,\dd\eta
			=\int_{\varOmega_r}|\zeta_2^{\mathrm{odd}}(x,y)|^2\,\dd x\,\dd y\\
			&=2\int_{G_2(r)}|\zeta_2^{\mathrm{odd}}(x,y)|^2\,\dd x\,\dd y
			=\int_{G_2(r)}|\zeta_2(x,y)|^2\,\dd x\,\dd y=1 .
		\end{aligned}
		\]
		By odd reflection across $x=0$~\cite{Damascelli,LevitinMangoubiPolterovich} and the unitary equivalence in \eqref{eq:intertwine}, $v_2\in\mathcal D(A_{\tau,\epsilon_2})$ and
		\[
		A_{\tau,\epsilon_2}v_2=E_2(r)v_2
		\quad\text{in }\unitdisk,\qquad v_2=0\quad\text{on }\partial\unitdisk.
		\]
		The lowest eigenvalue in this class therefore satisfies
		\begin{equation}\label{eq:right-extension-bound}
			\widetilde{\lambda}_1(A_{\tau,\epsilon_2})\le E_2(r).
		\end{equation}
		
		Conversely, choose a ground eigenfunction $f_2\in\mathcal D(A_{\tau,\epsilon_2})$ with $\|f_2\|_{L^2(\unitdisk)}=1$. It satisfies
		\[
		A_{\tau,\epsilon_2}f_2=\widetilde{\lambda}_1(A_{\tau,\epsilon_2})f_2
		\quad\text{in }\unitdisk,\qquad f_2=0\quad\text{on }\partial\unitdisk .
		\]
		On $G_2(r)$ define
		\[
		g_2(x,y)\coloneqq\sqrt{2}\,(\mathcal U_r^{-1}f_2)(x,y)
		=\sqrt{2/r}\,f_2(x/r,y).
		\]
		The Dirichlet condition for $f_2$ gives zero trace on the curved arc, and oddness in $\xi$ gives zero trace on $x=0$. By symmetry and the change of variables $x=r\xi$, $y=\eta$,
		\[
		\begin{aligned}
			\|g_2\|_{L^2(G_2(r))}^2
			&=\int_{G_2(r)}|g_2(x,y)|^2\,\dd x\,\dd y
			=\frac{2}{r}\int_{G_2(r)}|f_2(x/r,y)|^2\,\dd x\,\dd y\\
			&=2\int_{\unitdisk\cap\{\xi>0\}}|f_2(\xi,\eta)|^2\,\dd\xi\,\dd\eta
			=\int_{\unitdisk}|f_2(\xi,\eta)|^2\,\dd\xi\,\dd\eta=1 .
		\end{aligned}
		\]
		Applying the inverse stretch of Lemma~\ref{lem:ellipse-disk} and restricting the resulting odd eigenfunction to $G_2(r)$~\cite{Damascelli} gives
		\[
		-\Delta_{x,y}g_2=\widetilde{\lambda}_1(A_{\tau,\epsilon_2})g_2
		\quad\text{in }G_2(r),\qquad g_2=0\quad\text{on }\partial G_2(r).
		\]
		Since $E_2(r)$ is the lowest Dirichlet eigenvalue on $G_2(r)$, this gives
		\begin{equation}\label{eq:right-restriction-bound}
			E_2(r)\le\widetilde{\lambda}_1(A_{\tau,\epsilon_2}).
		\end{equation}
		Combining \eqref{eq:right-extension-bound} and \eqref{eq:right-restriction-bound} yields
		\[
		\widetilde{\lambda}_1(A_{\tau,\epsilon_2})=E_2(r).
		\]
		The same argument for $\epsilon_3=(1,-1)$, with reflection across $y=0$ and restriction to $G_3(r)$, gives
		\[
		\widetilde{\lambda}_1(A_{\tau,\epsilon_3})=E_3(r).
		\]
		This completes the proof of \eqref{eq:parity-ground-states}. Substitution of the two equalities into \eqref{eq:mixed-second-minimum} proves \eqref{eq:parity-second}.
	\end{proof}
	
	\begin{proof}[Proof of Lemma~\ref{lem:form}]
		Fix $\tau_\circ>0$ and $i\in\{1,2,3\}$. Write $\mathcal V_i\coloneqq V_{\epsilon_i}$ as in \eqref{eq:parity-classes}. For $\tau>0$, restricting the energy form of $A_\tau$ to $\mathcal V_i$ gives the sesquilinear form associated with $A_{\tau,\epsilon_i}$ on $\mathcal H_{\epsilon_i}$~\cite{Evans,Kato}. Explicitly,
		\[
		q_\tau[u,v]\coloneqq\int_{\unitdisk}
		\bigl(\tau\,\partial_\xi u\,\overline{\partial_\xi v}
		+\partial_\eta u\,\overline{\partial_\eta v}\bigr)\,\dd\xi\,\dd\eta,
		\qquad q_\tau[v]\coloneqq q_\tau[v,v].
		\]
		To apply Lemma~\ref{lem:kato}, extend the form to $\{z\in\mathbb C:|z-\tau_\circ|<\tau_\circ/2\}$ by
		\[
		q_z[u,v]\coloneqq\int_{\unitdisk}
		\bigl(z\,\partial_\xi u\,\overline{\partial_\xi v}
		+\partial_\eta u\,\overline{\partial_\eta v}\bigr)\,\dd\xi\,\dd\eta,
		\qquad u,v\in\mathcal V_i .
		\]
		The domain $\mathcal V_i$ is fixed, and $q_z[v]\coloneqq q_z[v,v]$ is affine in $z$, hence holomorphic. Set $\varkappa_z\coloneqq |z-\tau_\circ|/\tau_\circ\in[0,1/2)$. Since
		\[
		\tau_\circ\int_{\unitdisk }|\partial_\xi v|^2\dd\xi\dd\eta
		\le\int_{\unitdisk }
		\bigl(\tau_\circ|\partial_\xi v|^2+|\partial_\eta v|^2\bigr)\dd\xi\dd\eta
		=q_{\tau_\circ}[v],
		\]
		we have
		\[
		|q_z[v]-q_{\tau_\circ}[v]|
		=|z-\tau_\circ|\int_{\unitdisk }|\partial_\xi v|^2\dd\xi\dd\eta
		\le |z-\tau_\circ|\tau_\circ^{-1}q_{\tau_\circ}[v]
		=\varkappa_zq_{\tau_\circ}[v].
		\]
		The real and imaginary parts therefore satisfy
		\begin{align}
			\operatorname{Re}q_z[v]
			&=q_{\tau_\circ}[v]+\operatorname{Re}(q_z[v]-q_{\tau_\circ}[v])\notag\\*
			&\ge q_{\tau_\circ}[v]-|q_z[v]-q_{\tau_\circ}[v]|
			\ge(1-\varkappa_z)q_{\tau_\circ}[v]
			\ge\tfrac12q_{\tau_\circ}[v],\label{eq:real-form-lower}\\[2pt]
			\operatorname{Re}q_z[v]
			&=q_{\tau_\circ}[v]+\operatorname{Re}(q_z[v]-q_{\tau_\circ}[v])\notag\\*
			&\le q_{\tau_\circ}[v]+|q_z[v]-q_{\tau_\circ}[v]|
			\le(1+\varkappa_z)q_{\tau_\circ}[v]
			\le\tfrac32q_{\tau_\circ}[v],\label{eq:real-form-upper}\\[2pt]
			|\operatorname{Im}q_z[v]|
			&=|\operatorname{Im}(q_z[v]-q_{\tau_\circ}[v])|
			\le \varkappa_zq_{\tau_\circ}[v]\notag\\*
			&\le\frac{\varkappa_z}{1-\varkappa_z}\operatorname{Re}q_z[v]
			\le\operatorname{Re}q_z[v].\label{eq:imag-form-bound}
		\end{align}
		Use the gradient norm $\|v\|_{H^1_0(\unitdisk)}\coloneqq\|\nabla v\|_{L^2(\unitdisk)}$, equivalent to the $H^1$ norm by the Poincar\'e inequality~\cite{Evans}. From \eqref{eq:real-form-lower} and \eqref{eq:real-form-upper} we obtain
		\[
		\tfrac12\min\{1,\tau_\circ\}\,\|v\|_{H^1_0(\unitdisk)}^2
		\le \operatorname{Re}q_z[v]
		\le \tfrac32\max\{1,\tau_\circ\}\,\|v\|_{H^1_0(\unitdisk)}^2,
		\qquad v\in\mathcal V_i .
		\]
		The parity conditions define a closed subspace of $H^1_0(\unitdisk)$, so $\mathcal V_i$ is complete in the equivalent norm $(\operatorname{Re}q_z[v])^{1/2}$. Projecting $C_c^\infty(\unitdisk)$ onto this parity class gives a dense subspace of $\mathcal H_{\epsilon_i}$ contained in $\mathcal V_i$. By \eqref{eq:imag-form-bound}, the numerical range of $q_z$ lies in the sector with vertex $0$ and semi-angle $\pi/4$. Thus $q_z$ is a densely defined closed sectorial form~\cite{Kato}, symmetric for real $z$.
		
		By \eqref{eq:parity-spectral-union} and Lemma~\ref{lem:ellipse-disk}, the spectrum of $A_{\tau_\circ,\epsilon_i}$ is contained in the discrete Dirichlet spectrum of the corresponding bounded ellipse~\cite{Evans}. Hence $F_i(\tau_\circ)$ is isolated. Set $r_\circ\coloneqq\tau_\circ^{-1/2}$. We prove simplicity by contradiction. If $F_i(\tau_\circ)$ were not simple, there would be two linearly independent eigenfunctions $\varphi_{i,1},\varphi_{i,2}\in\mathcal D(A_{\tau_\circ,\epsilon_i})$ satisfying, for $k=1,2$,
		\[
		A_{\tau_\circ,\epsilon_i}\varphi_{i,k}=F_i(\tau_\circ)\varphi_{i,k}
		\quad\text{in }\unitdisk,\qquad \varphi_{i,k}=0\quad\text{on }\partial\unitdisk .
		\]
		
		For $i=1$, apply the inverse of the unitary stretch \eqref{eq:unitary-horizontal-stretch} to both eigenfunctions. Their images
		\[
		\widetilde\varphi_{1,k}(x,y)\coloneqq r_\circ^{-1/2}\varphi_{1,k}(x/r_\circ,y),
		\qquad (x,y)\in\varOmega_{r_\circ},\quad k=1,2,
		\]
		are linearly independent because the inverse stretch is injective. By \eqref{eq:three-branches} and \eqref{eq:ellipse-ground-states}, $F_1(\tau_\circ)=\lambda_1(\varOmega_{r_\circ})$. Thus \eqref{eq:intertwine} gives
		\[
		-\Delta_{x,y}\widetilde\varphi_{1,k}=\lambda_1(\varOmega_{r_\circ})\widetilde\varphi_{1,k}
		\quad\text{in }\varOmega_{r_\circ},\qquad
		\widetilde\varphi_{1,k}=0\quad\text{on }\partial\varOmega_{r_\circ}.
		\]
		This contradicts the simplicity of the principal Dirichlet eigenvalue on a bounded domain~\cite{Evans}.
		
		For $i=2$, we again argue by contradiction. The two eigenfunctions $\varphi_{2,1},\varphi_{2,2}$ are odd in $\xi$. Restrict them to $\unitdisk\cap\{\xi>0\}$ and set
		\[
		\widetilde\varphi_{2,k}(x,y)\coloneqq\sqrt{2/r_\circ}\,\varphi_{2,k}(x/r_\circ,y),
		\qquad (x,y)\in G_2(r_\circ),\quad k=1,2 .
		\]
		The Dirichlet condition on the disk gives zero trace on the curved arc, and oddness gives zero trace on $x=0$. Since $r_\circ^{-2}=\tau_\circ$ and $F_2(\tau_\circ)=E_2(r_\circ)$ by \eqref{eq:three-branches}, the chain rule gives
		\[
		-\Delta_{x,y}\widetilde\varphi_{2,k}=E_2(r_\circ)\widetilde\varphi_{2,k}
		\quad\text{in }G_2(r_\circ),\qquad
		\widetilde\varphi_{2,k}=0\quad\text{on }\partial G_2(r_\circ).
		\]
		If a linear combination of these two functions vanishes on $G_2(r_\circ)$, the same combination of $\varphi_{2,1},\varphi_{2,2}$ vanishes on the right half-disk and, by oddness, on the entire disk. Both coefficients must therefore be zero. The two independent eigenfunctions at $E_2(r_\circ)$ contradict the simplicity of the principal Dirichlet eigenvalue on a bounded domain~\cite{Evans,LotoreichikRohleder}. For $i=3$, restriction to $\unitdisk\cap\{\eta>0\}$ and oddness in $\eta$ give the same contradiction at $E_3(r_\circ)$. Thus, for every $\tau_\circ>0$ and $i\in\{1,2,3\}$,
		\begin{equation}\label{eq:parity-simple-isolated}
			\dim\ker\!\bigl(A_{\tau_\circ,\epsilon_i}-F_i(\tau_\circ)\bigr)=1,
			\qquad F_i(\tau_\circ)\text{ is isolated in }\spec(A_{\tau_\circ,\epsilon_i}).
		\end{equation}
		
		By \eqref{eq:parity-simple-isolated} and Lemma~\ref{lem:kato}, there is a real-analytic eigenvalue branch $e_i(t)$ through $F_i(\tau_\circ)$. For $t$ near $\tau_\circ$, it is the only eigenvalue in a fixed neighborhood of $F_i(\tau_\circ)$. For real $t$ with $|t-\tau_\circ|<\tau_\circ/2$, dividing \eqref{eq:real-form-lower} and \eqref{eq:real-form-upper} at $z=t$ by $\|v\|_{L^2(\unitdisk)}^2$ gives, for every $0\ne v\in\mathcal V_i$,
		\[
		(1-\varkappa_t)\frac{q_{\tau_\circ}[v]}{\|v\|_{L^2(\unitdisk)}^2}
		\le \frac{q_t[v]}{\|v\|_{L^2(\unitdisk)}^2}
		\le (1+\varkappa_t)\frac{q_{\tau_\circ}[v]}{\|v\|_{L^2(\unitdisk)}^2}.
		\]
		Both factors $1\pm\varkappa_t$ are positive and independent of $v$. By the Rayleigh principle~\cite{Courant,Teschl},
		\[
		F_i(s)=\inf_{0\ne v\in\mathcal V_i}\frac{q_s[v]}{\|v\|_{L^2(\unitdisk)}^2},\qquad s>0.
		\]
		Taking the infimum over $0\ne v\in\mathcal V_i$ in each of the three terms therefore gives
		\[
		(1-\varkappa_t)F_i(\tau_\circ)\le F_i(t)\le (1+\varkappa_t)F_i(\tau_\circ).
		\]
		Thus $F_i(t)\to F_i(\tau_\circ)$ as $t\to\tau_\circ$. In particular, $F_i(t)$ lies in the isolation neighborhood and equals $e_i(t)$ for all $t$ sufficiently close to $\tau_\circ$. Since $\tau_\circ>0$ was arbitrary, $F_i$ is real analytic on $(0,\infty)$. Equation~\eqref{eq:three-branches} gives the same conclusion for $E_i$, and $E_1>0$ gives it for $X$ and $Y$.
	\end{proof}
	
	\begin{proof}[Proof of Lemma~\ref{lem:circle-endpoint}]
		For $r\ge1$, \eqref{eq:ratio-minimum} gives
		\[
		R(r)=\min\{X(r),Y(r)\}
		=\frac{E_2(r)+E_3(r)-|E_2(r)-E_3(r)|}{2E_1(r)}.
		\]
		By Lemma~\ref{lem:form}, each of $E_1,E_2,E_3$ is continuous at every $r>0$. Since $E_1>0$, the displayed formula gives continuity of $R$ on $[1,\infty)$. The unit half-disks have $E_2(1)=E_3(1)=j_{1,1}^2$~\cite{DaugeLafrancheOurmieres}. The unit disk has $E_1(1)=\lambda_1(\unitdisk)=j_{0,1}^2$ and $\lambda_2(\unitdisk)=j_{1,1}^2$~\cite{Courant}. These values give
		\begin{equation}\label{eq:disk-branch-value}
			X(1)=Y(1)=R_*.
		\end{equation}
		Taking the right-hand limit gives
		\[
		\lim_{r\downarrow1}R(r)
		=\frac{2j_{1,1}^2}{2j_{0,1}^2}
		=R_*=\frac{\lambda_2(\unitdisk)}{\lambda_1(\unitdisk)}=R(1).
		\]
	\end{proof}
	
	\paperappendix{Proof of Lemma~\ref*{lem:log-derivative-order} and the intermediate lemmas}\label{sec:separated-estimates}
	To prove Lemma~\ref{lem:log-derivative-order}, we first separate the eigenvalue equations for $E_1(r),E_2(r),E_3(r)$ into angular and radial equations with a common separation constant for each $i$.
	
	Fix $r>1$. Recall from \eqref{eq:ellipse-ground-states} that $E_1(r),E_2(r),E_3(r)$ are the first Dirichlet eigenvalues of the full ellipse $G_1(r)$, the right half-ellipse $G_2(r)$, and the upper half-ellipse $G_3(r)$, respectively. On a bounded domain, the principal Dirichlet eigenvalue is simple~\cite{Evans}. For $i\in\{1,2,3\}$, let $w_i$ be the unique positive eigenfunction satisfying
	\begin{equation}\label{eq:ground-normalization}
		-\Delta_{x,y}w_i=E_i(r)w_i\quad\text{in }G_i(r),\qquad
		w_i=0\quad\text{on }\partial G_i(r),\qquad
		\int_{G_i(r)} w_i^2\,\dd x\,\dd y=1 .
	\end{equation}
	By Lemma~\ref{lem:ground-reflection}, $w_1$ is symmetric about both coordinate axes, $w_2$ about the $x$-axis, and $w_3$ about the $y$-axis. Each $w_i$ is therefore determined by its restriction to the quarter-ellipse $Q_r\coloneqq\varOmega_r\cap\{x>0,y>0\}$. All three vanish on the curved arc. For $0<x<r$ and $0<y<1$, Lemma~\ref{lem:ground-reflection} and the Dirichlet conditions on the straight sides give
	\begin{equation}\label{eq:quarter-cartesian-boundary}
		\begin{aligned}
			\partial_y w_1(x,0)&=0, & \partial_x w_1(0,y)&=0,\\
			\partial_y w_2(x,0)&=0, & w_2(0,y)&=0,\\
			w_3(x,0)&=0,            & \partial_x w_3(0,y)&=0.
		\end{aligned}
	\end{equation}
	
	To find coordinates in which the restrictions of $w_i$ to $Q_r$ separate, we follow Hezari and Zelditch~\cite{HZcoords} and introduce the elliptic coordinate map
	\begin{equation}\label{eq:elliptic-coordinate-map}
		\varPhi\colon\mathcal C_\sigma\longrightarrow Q_r,\qquad
		\varPhi(\mu,\theta)\coloneqq\bigl(d\cosh\mu\cos\theta,\ d\sinh\mu\sin\theta\bigr),
	\end{equation}
	where
	\[
	d\coloneqq\sqrt{r^2-1},\qquad \sigma\coloneqq\tfrac12\log\frac{r+1}{r-1},
	\qquad \mathcal C_\sigma\coloneqq(0,\sigma)\times(0,\pi/2).
	\]
	The same formula extends $\varPhi$ to a continuous bijection from $\overline{\mathcal C_\sigma}$ onto $\overline{Q_r}$. Its inverse on $\overline{Q_r}$ is continuous by compactness~\cite{HZcoords,Rudin}. On $\mathcal C_\sigma$ the coordinate vectors are orthogonal, and their common scale factor $\metricfactor$ satisfies~\cite{HZcoords,NIST}
	\begin{equation}\label{eq:coord-metric}
		\begin{gathered}
			\metricfactor(\mu,\theta)\coloneqq d\sqrt{\sinh^2\mu+\sin^2\theta},\\
			|\partial_\mu\varPhi|^2=|\partial_\theta\varPhi|^2
			=\det\nabla_{\mu,\theta}\varPhi=\metricfactor(\mu,\theta)^2.
		\end{gathered}
	\end{equation}
	Since the Jacobian determinant in \eqref{eq:coord-metric} is positive on $\mathcal C_\sigma$, the inverse function theorem implies that $\varPhi\colon\mathcal C_\sigma\to Q_r$ is a diffeomorphism~\cite{Rudin}. In these coordinates $\Delta_{x,y}$ acts as $\metricfactor^{-2}(\partial_\mu^2+\partial_\theta^2)$~\cite{HZcoords,NIST}, so for $i=1,2,3$ the eigenvalue equation and the condition on the curved arc become
	\[
	\begin{aligned}
		-(\partial_\mu^2+\partial_\theta^2)(w_i\circ\varPhi)
		&=E_i(r)\metricfactor^2(w_i\circ\varPhi) &&\text{in }\mathcal C_\sigma,\\
		w_i\circ\varPhi&=0 &&\text{on }\partial\mathcal C_\sigma\cap\{\mu=\sigma\}.
	\end{aligned}
	\]
	
	We use Lemma~\ref{lem:neves-modes} to construct a positive separated solution with an eigenvalue to be determined. After reflection, this solution will be a positive Dirichlet eigenfunction on $G_i(r)$, so its eigenvalue must be $E_i(r)$. Simplicity will then show that $w_i\circ\varPhi$ is a multiple of the separated solution.
	
	To match \eqref{eq:quarter-cartesian-boundary} and the Dirichlet condition on the curved arc, take $\alpha=\sigma$ in \eqref{eq:neves-angular-radial} and impose the following endpoint conditions.
	\begin{equation}\label{eq:separation-endpoint-choices}
		\begin{alignedat}{4}
			\text{When }i=1,\quad &\vartheta'(0)=0, &\qquad& \vartheta'(\pi/2)=0, &\qquad& m'(0)=0, &\qquad& m(\sigma)=0.\\
			\text{When }i=2,\quad &\vartheta'(0)=0, &\qquad& \vartheta(\pi/2)=0,  &\qquad& m'(0)=0, &\qquad& m(\sigma)=0.\\
			\text{When }i=3,\quad &\vartheta(0)=0,  &\qquad& \vartheta'(\pi/2)=0, &\qquad& m(0)=0,  &\qquad& m(\sigma)=0.
		\end{alignedat}
	\end{equation}
	For each $i$, let $(\beta_i(r),\gamma_i(r))\in(0,\infty)\times\mathbb R$ denote the unique parameter pair in \eqref{eq:neves-angular-radial} given by Lemma~\ref{lem:neves-modes} for $\alpha=\sigma$ and the boundary conditions in row $i$ of \eqref{eq:separation-endpoint-choices}. Let $m_i,\vartheta_i$ be the corresponding positive factors. The coefficients in \eqref{eq:neves-angular-radial} extend smoothly past the endpoints, so ordinary differential equation regularity gives $m_i\in C^\infty([0,\sigma])$ and $\vartheta_i\in C^\infty([0,\pi/2])$~\cite{TeschlODE}. For $(x,y)\in\overline{Q_r}$, define
	\[
	\psi_i(x,y)\coloneqq m_i(\mu)\vartheta_i(\theta),
	\qquad (\mu,\theta)=\varPhi^{-1}(x,y).
	\]
	
	For $(x,y)=\varPhi(\mu,\theta)\in Q_r$, the coordinate formula for the Laplacian and the two equations in \eqref{eq:neves-angular-radial} give
	\begin{align*}
		-\metricfactor(\mu,\theta)^2(\Delta_{x,y}\psi_i)(x,y)
		&=-\bigl(\partial_\mu^2+\partial_\theta^2\bigr)
		\bigl(m_i(\mu)\vartheta_i(\theta)\bigr)\\
		&=-m_i''(\mu)\vartheta_i(\theta)-m_i(\mu)\vartheta_i''(\theta)\\
		&=\bigl(2\beta_i(r)\cosh(2\mu)-\gamma_i(r)\bigr)m_i(\mu)\vartheta_i(\theta)\\
		&\quad+\bigl(\gamma_i(r)-2\beta_i(r)\cos(2\theta)\bigr)m_i(\mu)\vartheta_i(\theta)\\
		&=2\beta_i(r)\bigl(\cosh(2\mu)-\cos(2\theta)\bigr)\psi_i(x,y)\\
		&=4\beta_i(r)\bigl(\sinh^2\mu+\sin^2\theta\bigr)\psi_i(x,y)\\
		&=\frac{4\beta_i(r)}{d^2}\metricfactor(\mu,\theta)^2\psi_i(x,y),
	\end{align*}
	where the last equality uses \eqref{eq:coord-metric}. Since $\metricfactor(\mu,\theta)>0$ on $\mathcal C_\sigma$, division and the condition $m_i(\sigma)=0$ give
	\[
	-\Delta_{x,y}\psi_i=\frac{4\beta_i(r)}{d^2}\psi_i
	\quad\text{in }Q_r,\qquad \psi_i=0\quad\text{on }\partial Q_r\cap\partial\varOmega_r.
	\]
	By Lemma~\ref{lem:neves-modes}, each factor is positive in its open interval. By the existence and uniqueness theorem for linear ordinary differential equations~\cite{Zettl}, a solution whose value and derivative both vanish at an endpoint is identically zero. Each factor is therefore strictly positive at its Neumann endpoints. Using the Dirichlet conditions in \eqref{eq:separation-endpoint-choices} and the definition of $\psi_i$ on $\overline{Q_r}$, we obtain
	\begin{equation}\label{eq:quarter-positive-sets}
		\begin{aligned}
			\{(x,y)\in\overline{Q_r}:\psi_1(x,y)>0\}
			&=\{(x,y)\in\varOmega_r:x\ge 0,\ y\ge 0\},\\
			\{(x,y)\in\overline{Q_r}:\psi_2(x,y)>0\}
			&=\{(x,y)\in\varOmega_r:x>0,\ y\ge 0\},\\
			\{(x,y)\in\overline{Q_r}:\psi_3(x,y)>0\}
			&=\{(x,y)\in\varOmega_r:x\ge 0,\ y>0\}.
		\end{aligned}
	\end{equation}
	By \eqref{eq:elliptic-coordinate-map} and \eqref{eq:separation-endpoint-choices}, the conditions on the straight sides are, for $0<x<r$ and $0<y<1$,
	\begin{equation}\label{eq:quarter-product-boundary}
		\begin{aligned}
			\partial_y\psi_1(x,0)&=0, & \partial_x\psi_1(0,y)&=0,\\
			\partial_y\psi_2(x,0)&=0, & \psi_2(0,y)&=0,\\
			\psi_3(x,0)&=0,            & \partial_x\psi_3(0,y)&=0.
		\end{aligned}
	\end{equation}
	These boundary conditions give even extensions across both axes for $i=1$, across the $x$-axis for $i=2$, and across the $y$-axis for $i=3$. Define
	\[
	\begin{aligned}
		\widetilde\psi_1(x,y)&\coloneqq\psi_1(|x|,|y|), &&(x,y)\in G_1(r),\\
		\widetilde\psi_2(x,y)&\coloneqq\psi_2(x,|y|),   &&(x,y)\in G_2(r),\\
		\widetilde\psi_3(x,y)&\coloneqq\psi_3(|x|,y),   &&(x,y)\in G_3(r).
	\end{aligned}
	\]
	Under \eqref{eq:separation-endpoint-choices} and \eqref{eq:quarter-product-boundary}, these extensions are the restrictions to $G_i(r)$ of the corresponding separated Dirichlet eigenfunctions on the full ellipse~\cite{HZcoords,Neves}. Hence
	\[
	-\Delta_{x,y}\widetilde\psi_i=\frac{4\beta_i(r)}{d^2}\widetilde\psi_i
	\quad\text{in }G_i(r),\qquad \widetilde\psi_i=0\quad\text{on }\partial G_i(r).
	\]
	For every $(x,y)\in G_i(r)$, the reflected point in the definition of $\widetilde\psi_i(x,y)$ belongs to the positivity set in row $i$ of \eqref{eq:quarter-positive-sets}. Hence $\widetilde\psi_i>0$ throughout $G_i(r)$.
	
	Every real Dirichlet eigenfunction on $G_i(r)$ with eigenvalue above $E_i(r)$ changes sign because it is orthogonal to the positive first eigenfunction $w_i$~\cite{BrascoFranzina,Evans}. Since $\widetilde\psi_i$ is strictly positive on $G_i(r)$, its eigenvalue must be $E_i(r)$. Thus
	\begin{equation}\label{eq:ellipse-beta-eigenvalue}
		\frac{4\beta_i(r)}{d^2}=E_i(r),\qquad i=1,2,3 .
	\end{equation}
	The principal Dirichlet eigenspace on a bounded domain is one-dimensional~\cite{Evans}, so $w_i$ is a positive multiple of $\widetilde\psi_i$. Restricting to $Q_r$ and rescaling $m_i,\vartheta_i$, we obtain positive smooth factors $M_i,\varTheta_i$ with $\|\varTheta_i\|_{L^2(0,\pi/2)}=1$ such that
	\begin{equation}\label{eq:factors}
		(w_i\circ\varPhi)(\mu,\theta)=M_i(\mu)\varTheta_i(\theta),
		\qquad (\mu,\theta)\in\mathcal C_\sigma,\quad i=1,2,3 .
	\end{equation}
	The factors depend on the fixed value of $r$. Both equations in \eqref{eq:neves-angular-radial} are linear and homogeneous, as are the boundary conditions in row $i$ of \eqref{eq:separation-endpoint-choices}. Since $M_i$ and $\varTheta_i$ in \eqref{eq:factors} are constant multiples of $m_i$ and $\vartheta_i$, respectively, they satisfy the same radial and angular boundary value problems with parameters $(\beta_i(r),\gamma_i(r))$. By \eqref{eq:ellipse-beta-eigenvalue}, $2\beta_i(r)=d^2E_i(r)/2$. Substituting this identity into \eqref{eq:neves-angular-radial} gives
	\begin{equation}\label{eq:separated-system}
		\begin{aligned}
			\varTheta_i''(\theta)+\bigl(\gamma_i(r)-\tfrac{d^2 E_i(r)}{2}\cos(2\theta)\bigr)\varTheta_i(\theta)&=0,
			&&0<\theta<\pi/2,\\
			M_i''(\mu)-\bigl(\gamma_i(r)-\tfrac{d^2 E_i(r)}{2}\cosh(2\mu)\bigr)M_i(\mu)&=0,
			&&0<\mu<\sigma .
		\end{aligned}
	\end{equation}
	
	For $r>1$ and $i\in\{1,2,3\}$, let $\varTheta_i$ be the angular factor in \eqref{eq:factors} and define
	\begin{equation}\label{eq:moments}
		H_r(\theta)\coloneqq\sqrt{\cos^2\theta+r^2\sin^2\theta},\qquad
		\varUpsilon_i(r)\coloneqq\frac{\int_0^{\pi/2}\cos^2\theta\,\varTheta_i(\theta)^2/H_r(\theta)^2\,d\theta}
		{\int_0^{\pi/2}\varTheta_i(\theta)^2/H_r(\theta)^2\,d\theta}.
	\end{equation}
	The next two lemmas use these separated solutions to prove Lemma~\ref{lem:log-derivative-order}. Lemma~\ref{lem:moments} expresses each logarithmic derivative in terms of its angular moment, and Lemma~\ref{lem:moment-order} compares the three moments.
	
	\begin{lemma}\label{lem:moments}
		For every $r>1$,
		\begin{equation}\label{eq:log-energy}
			\frac{E_i'(r)}{E_i(r)}=-\frac2r \varUpsilon_i(r),\qquad i\in\{1,2,3\}.
		\end{equation}
	\end{lemma}
	\begin{proof}
		Fix $r>1$ and $i\in\{1,2,3\}$. We use the ground eigenvalue $E_i(r)$ in \eqref{eq:ellipse-ground-states} and the factors $M_i,\varTheta_i$ in \eqref{eq:factors}. By \eqref{eq:elliptic-coordinate-map}, a point on the arc $\mu=\sigma$ is given by
		\[
		(x,y)=\varPhi(\sigma,\theta)
		=\bigl(d\cosh\sigma\cos\theta,\,d\sinh\sigma\sin\theta\bigr)
		=(r\cos\theta,\sin\theta),\qquad 0<\theta<\pi/2,
		\]
		and therefore its outward unit normal is
		\[
		n=\frac{(\cos\theta/r,\,\sin\theta)}
		{\sqrt{\cos^2\theta/r^2+\sin^2\theta}}
		=\frac{(\cos\theta,r\sin\theta)}{H_r(\theta)}.
		\]
		For $p\coloneqq(x,y)$ on this arc and the horizontal velocity field $\upsilon(x,y)\coloneqq(x/r,0)$, it follows that
		\begin{equation}\label{eq:quarter-arc-geometry}
			\begin{aligned}
				\dd S
				&=\sqrt{(-r\sin\theta)^2+\cos^2\theta}\,\dd\theta
				=H_r(\theta)\,\dd\theta,\\
				p\cdot n
				&=\frac{(r\cos\theta)\cos\theta+(\sin\theta)(r\sin\theta)}{H_r(\theta)}
				=\frac{r(\cos^2\theta+\sin^2\theta)}{H_r(\theta)}
				=\frac{r}{H_r(\theta)},\\
				\upsilon\cdot n
				&=\frac{(\cos\theta)\cos\theta+0\cdot r\sin\theta}{H_r(\theta)}
				=\frac{\cos^2\theta}{H_r(\theta)}.
			\end{aligned}
		\end{equation}
		Here $\dd S$ denotes the arclength element on $\partial\varOmega_r$.
		
		Let $\widetilde w_1\coloneqq w_1$ on $\varOmega_r$. For $i=2,3$, let $\widetilde w_i$ be the odd extension of $w_i$ across the straight edge of $G_i(r)$. These extensions are Dirichlet eigenfunctions on $\varOmega_r$ at $E_i(r)$ by the reflection argument in the proof of Lemma~\ref{lem:parity}. Elliptic regularity on the smooth ellipse gives $\widetilde w_i\in C^\infty(\overline{\varOmega_r})$~\cite{Evans,McLean}. Set
		\[
		N_i\coloneqq\int_{\varOmega_r}\widetilde w_i^2\,\dd x\,\dd y .
		\]
		By the normalization in \eqref{eq:ground-normalization} and reflection symmetry, $N_1=1$ and $N_2=N_3=2$.
		Differentiating \eqref{eq:elliptic-coordinate-map} gives $\partial_\mu\varPhi(\sigma,\theta)=(\cos\theta,r\sin\theta)=H_r(\theta)n$. Equation~\eqref{eq:factors} and the boundary chain rule give
		\[
		\begin{aligned}
			\partial_\mu(w_i\circ\varPhi)(\sigma,\theta)
			&=M_i'(\sigma)\varTheta_i(\theta),\\
			\partial_\mu(w_i\circ\varPhi)(\sigma,\theta)
			&=(\nabla_{x,y}w_i\circ\varPhi)(\sigma,\theta)\cdot\partial_\mu\varPhi(\sigma,\theta)\\
			&=(\nabla_{x,y}w_i\circ\varPhi)(\sigma,\theta)\cdot H_r(\theta)n
			=H_r(\theta)\partial_n w_i .
		\end{aligned}
		\]
		Since $H_r(\theta)>0$, comparing these expressions gives
		\begin{equation}\label{eq:quarter-arc-normal-derivative}
			(\partial_n w_i)\bigl(\varPhi(\sigma,\theta)\bigr)
			=\frac{M_i'(\sigma)\varTheta_i(\theta)}{H_r(\theta)},\qquad 0<\theta<\pi/2.
		\end{equation}
		
		Set $\widehat v_i\coloneqq N_i^{-1/2}\widetilde w_i$ and $b_*(\xi,\eta)\coloneqq(\mathcal U_r\widehat v_i)(\xi,\eta)=\sqrt r\,\widehat v_i(r\xi,\eta)$, where $\mathcal U_r$ is the unitary stretch defined in \eqref{eq:unitary-horizontal-stretch}. The stretch preserves the parity of $\widetilde w_i$. Thus, with the reflection operators and sign pairs from \eqref{eq:reflections-signs}, $\mathscr S_j b_*=(\epsilon_i)_j b_*$ for $j=1,2$. At $\tau=r^{-2}$, the intertwining relation \eqref{eq:intertwine} and the block domain \eqref{eq:disk-operators} give $b_*\in\mathcal D(A_{\tau,\epsilon_i})$. With $F_i$ defined in \eqref{eq:parity-ground-value} and $E_i(r)=F_i(\tau)$ by \eqref{eq:three-branches}, we obtain
		\[
		\begin{aligned}
			A_{\tau,\epsilon_i}b_*&=A_\tau b_*=\mathcal U_r(-\Delta_{x,y}\widehat v_i)\\
			&=E_i(r)b_*=F_i(\tau)b_*\quad\text{in }\unitdisk,\qquad b_*=0\quad\text{on }\partial\unitdisk,\\
			\|b_*\|_{L^2(\unitdisk)}^2&=\|\widehat v_i\|_{L^2(\varOmega_r)}^2
			=N_i^{-1}\int_{\varOmega_r}\widetilde w_i^2\,\dd x\,\dd y=1 .
		\end{aligned}
		\]
		By \eqref{eq:parity-simple-isolated} with $\tau_\circ=\tau$, this eigenvalue is simple and isolated. Applying the Hellmann--Feynman formula in Lemma~\ref{lem:kato} to the form $q_\tau$ defined in the proof of Lemma~\ref{lem:form} in Appendix~\ref{sec:intermediate} gives
		\[
		F_i'(\tau)=\int_{\unitdisk}|\partial_\xi b_*|^2\,\dd\xi\,\dd\eta .
		\]
		Using \eqref{eq:three-branches} and $b_*(\xi,\eta)=\sqrt r\,\widehat v_i(r\xi,\eta)$, we obtain
		\begin{align*}
			E_i'(r)
			&=-2r^{-3}F_i'(r^{-2})
			=-2r^{-3}\int_{\unitdisk}|\partial_\xi b_*(\xi,\eta)|^2\,\dd\xi\,\dd\eta\\
			&=-2r^{-3}\int_{\unitdisk}
			\left|\partial_\xi\bigl(\sqrt r\,\widehat v_i(r\xi,\eta)\bigr)\right|^2\,\dd\xi\,\dd\eta\\
			&=-2r^{-3}\int_{\unitdisk}r^3
			\left|(\partial_x\widehat v_i)(r\xi,\eta)\right|^2\,\dd\xi\,\dd\eta\\*
			&=-\frac{2}{r}\int_{\varOmega_r}|\partial_x\widehat v_i(x,y)|^2\,\dd x\,\dd y ,
		\end{align*}
		where the last step uses $x=r\xi$, $y=\eta$ and $\dd x\,\dd y=r\,\dd\xi\,\dd\eta$.
		
		We apply the Rellich identity \eqref{eq:rellich-comm} of Hassell and Tao~\cite{HassellTao} on $\varOmega_r$ with $u\coloneqq\widehat v_i$, first for $V(x,y)=\upsilon(x,y)=(x/r,0)$ and then for $V(x,y)=p=(x,y)$. In the following calculation, write $\Delta\coloneqq\Delta_{x,y}$. Then $-\Delta u=E_i(r)u$ in $\varOmega_r$, $u=0$ on $\partial\varOmega_r$, and $\int_{\varOmega_r}u^2\,\dd x\,\dd y=1$. We compute the two commutators using the product rule
		\[
		\begin{aligned}
			\Delta(xu_x)&=(xu_x)_{xx}+(xu_x)_{yy}
			=2u_{xx}+x(u_{xxx}+u_{xyy})=2u_{xx}+x(\Delta u)_x,\\
			\Delta(yu_y)&=(yu_y)_{xx}+(yu_y)_{yy}
			=2u_{yy}+y(u_{xxy}+u_{yyy})=2u_{yy}+y(\Delta u)_y .
		\end{aligned}
		\]
		
		For $\upsilon=(x/r,0)$, the operator in Lemma~\ref{lem:rellich} is $\mathscr T_\upsilon=(x/r)\partial_x$. Hence
		\[
		\begin{aligned}
			[-\Delta,\mathscr T_\upsilon]u
			&=-\frac1r\Delta(xu_x)+\frac xr(\Delta u)_x\\
			&=-\frac1r\bigl(2u_{xx}+x(\Delta u)_x\bigr)+\frac xr(\Delta u)_x
			=-\frac2r u_{xx}.
		\end{aligned}
		\]
		Let $n_x$ denote the $x$-component of the outward unit normal. Substituting this commutator into \eqref{eq:rellich-comm} and integrating by parts in $x$ gives
		\[
		\begin{aligned}
			\int_{\partial\varOmega_r}(\upsilon\cdot n)(\partial_nu)^2\,\dd S(p)
			&=\int_{\varOmega_r}u[-\Delta,\mathscr T_\upsilon]u\,\dd x\,\dd y
			=-\frac2r\int_{\varOmega_r}u\,u_{xx}\,\dd x\,\dd y\\
			&=\frac2r\int_{\varOmega_r}|u_x|^2\,\dd x\,\dd y
			-\frac2r\int_{\partial\varOmega_r}u\,u_x n_x\,\dd S(p)\\
			&=\frac2r\int_{\varOmega_r}|u_x|^2\,\dd x\,\dd y
			=-E_i'(r).
		\end{aligned}
		\]
		The boundary term vanishes because $u=0$ on $\partial\varOmega_r$. The last equality uses the expression for $E_i'(r)$ obtained above from the Hellmann--Feynman formula.
		
		For the dilation field $p=(x,y)$, we have $\mathscr T_p=x\partial_x+y\partial_y$. Using both product rules gives
		\[
		\begin{aligned}
			[-\Delta,\mathscr T_p]u
			&=-\Delta(xu_x)-\Delta(yu_y)+x(\Delta u)_x+y(\Delta u)_y\\
			&=-2u_{xx}-x(\Delta u)_x-2u_{yy}-y(\Delta u)_y
			+x(\Delta u)_x+y(\Delta u)_y\\
			&=-2\Delta u=2E_i(r)u .
		\end{aligned}
		\]
		Substitution into \eqref{eq:rellich-comm} gives
		\[
		\begin{aligned}
			\int_{\partial\varOmega_r}(p\cdot n)(\partial_nu)^2\,\dd S(p)
			&=\int_{\varOmega_r}u[-\Delta,\mathscr T_p]u\,\dd x\,\dd y\\
			&=2E_i(r)\int_{\varOmega_r}u^2\,\dd x\,\dd y=2E_i(r).
		\end{aligned}
		\]
		
		Since $u=N_i^{-1/2}\widetilde w_i$ and $N_i$ is independent of $(x,y)$, we have $(\partial_nu)^2=N_i^{-1}(\partial_n\widetilde w_i)^2$. Substituting this into both boundary integrals and multiplying by $N_i$ gives
		\[
		\begin{aligned}
			-E_i'(r)N_i
			&=N_i\int_{\partial\varOmega_r}(\upsilon\cdot n)(\partial_nu)^2\,\dd S(p)
			=\int_{\partial\varOmega_r}(\upsilon\cdot n)(\partial_n\widetilde w_i)^2\,\dd S(p),\\
			2E_i(r)N_i
			&=N_i\int_{\partial\varOmega_r}(p\cdot n)(\partial_nu)^2\,\dd S(p)
			=\int_{\partial\varOmega_r}(p\cdot n)(\partial_n\widetilde w_i)^2\,\dd S(p).
		\end{aligned}
		\]
		The factors $\upsilon\cdot n$ and $p\cdot n$ are invariant under both coordinate reflections. The normal derivative of $\widetilde w_i$ has the same parity as $\widetilde w_i$, so its square is also invariant. Each boundary integral is therefore four times the corresponding integral over the first-quadrant arc. On this arc $\widetilde w_i$ agrees with $w_i$, so
		\[
		\begin{aligned}
			-E_i'(r)N_i&=4\int_{\partial\varOmega_r\cap\{x>0,\,y>0\}}
			(\upsilon\cdot n)(\partial_n w_i)^2\,\dd S(p),\\
			2E_i(r)N_i&=4\int_{\partial\varOmega_r\cap\{x>0,\,y>0\}}
			(p\cdot n)(\partial_n w_i)^2\,\dd S(p).
		\end{aligned}
		\]
		Substituting \eqref{eq:quarter-arc-geometry} and \eqref{eq:quarter-arc-normal-derivative} into these integrals gives
		\[
		\begin{aligned}
			E_i'(r)N_i
			&=-4\int_0^{\pi/2}\frac{\cos^2\theta}{H_r(\theta)}
			\left(\frac{M_i'(\sigma)\varTheta_i(\theta)}{H_r(\theta)}\right)^2 H_r(\theta)\,\dd\theta\\
			&=-4M_i'(\sigma)^2\int_0^{\pi/2}
			\frac{\cos^2\theta\,\varTheta_i(\theta)^2}{H_r(\theta)^2}\,\dd\theta,\\
			2E_i(r)N_i
			&=4\int_0^{\pi/2}\frac{r}{H_r(\theta)}
			\left(\frac{M_i'(\sigma)\varTheta_i(\theta)}{H_r(\theta)}\right)^2 H_r(\theta)\,\dd\theta\\
			&=4rM_i'(\sigma)^2\int_0^{\pi/2}
			\frac{\varTheta_i(\theta)^2}{H_r(\theta)^2}\,\dd\theta .
		\end{aligned}
		\]
		Since $2E_i(r)N_i>0$, dividing the first identity by the second and using \eqref{eq:moments} gives
		\[
		\frac{E_i'(r)}{E_i(r)}
		=2\frac{E_i'(r)N_i}{2E_i(r)N_i}
		=-\frac{2}{r}\,
		\frac{\displaystyle\int_0^{\pi/2}\cos^2\theta\,\varTheta_i(\theta)^2/H_r(\theta)^2\,\dd\theta}
		{\displaystyle\int_0^{\pi/2}\varTheta_i(\theta)^2/H_r(\theta)^2\,\dd\theta}
		=-\frac{2}{r}\varUpsilon_i(r) .\qedhere
		\]
		
	\end{proof}
	
	Since the factor $-2/r$ in \eqref{eq:log-energy} is negative, the proof of Lemma~\ref{lem:log-derivative-order} reduces to the following comparison of the three angular moments.
	
	\begin{lemma}\label{lem:moment-order}
		For every $r>1$, the angular moments in \eqref{eq:moments} satisfy
		\begin{equation}\label{eq:moment-order}
			\varUpsilon_2(r)>\varUpsilon_1(r)>\varUpsilon_3(r).
		\end{equation}
	\end{lemma}
	\begin{proof}
		Fix $r>1$ and let $\varTheta_i$ be the positive angular factors in \eqref{eq:factors}. We first determine the monotonicity of $\varTheta_2/\varTheta_1$ and $\varTheta_3/\varTheta_1$ on $(0,\pi/2)$.
		For $i=2,3$, define the angular Wronskian by $W_i\coloneqq\varTheta_1\varTheta_i'-\varTheta_1'\varTheta_i$. Differentiating and substituting the angular equations from \eqref{eq:separated-system} gives
		\begin{equation}\label{eq:angular-wronskian}
			\begin{aligned}
				W_i'(\theta)&=\varTheta_1\varTheta_i''-\varTheta_1''\varTheta_i\\
				&=\left[\frac{d^2}{2}\bigl(E_i(r)-E_1(r)\bigr)\cos(2\theta)
				-\bigl(\gamma_i(r)-\gamma_1(r)\bigr)\right]\varTheta_1\varTheta_i .
			\end{aligned}
		\end{equation}
		
		The factors $M_i$ and $\varTheta_i$ are constant multiples of $m_i$ and $\vartheta_i$, respectively, and hence inherit the homogeneous boundary conditions in \eqref{eq:separation-endpoint-choices}. Explicitly,
		\begin{equation}\label{eq:factor-endpoint-conditions}
			\begin{alignedat}{4}
				i=1,\quad &\varTheta_1'(0)=0, &\qquad& \varTheta_1'(\pi/2)=0, &\qquad& M_1'(0)=0, &\qquad& M_1(\sigma)=0,\\
				i=2,\quad &\varTheta_2'(0)=0, &\qquad& \varTheta_2(\pi/2)=0,  &\qquad& M_2'(0)=0, &\qquad& M_2(\sigma)=0,\\
				i=3,\quad &\varTheta_3(0)=0,  &\qquad& \varTheta_3'(\pi/2)=0, &\qquad& M_3(0)=0,  &\qquad& M_3(\sigma)=0.
			\end{alignedat}
		\end{equation}
		By the first two rows of \eqref{eq:factor-endpoint-conditions}, $M_1M_2'-M_1'M_2$ vanishes at both endpoints. Using the radial equations in \eqref{eq:separated-system}, we obtain
		\[
		\begin{aligned}
			0&=[M_1M_2'-M_1'M_2]_0^\sigma
			=\int_0^\sigma (M_1M_2''-M_1''M_2)\dd\mu\\
			&=\bigl(\gamma_2(r)-\gamma_1(r)\bigr)\int_0^\sigma M_1M_2\dd\mu
			-\frac{d^2}{2}\bigl(E_2(r)-E_1(r)\bigr)\int_0^\sigma\cosh(2\mu)M_1M_2\dd\mu .
		\end{aligned}
		\]
		By \eqref{eq:half-ellipse-gap}, $E_2(r)-E_1(r)>0$. Since $M_1M_2>0$ and $\cosh(2\mu)>1$ on $(0,\sigma)$, the radial identity gives, for every $\theta\in(0,\pi/2)$,
		\[
		\begin{aligned}
			\gamma_2(r)-\gamma_1(r)
			&=\frac{d^2}{2}\bigl(E_2(r)-E_1(r)\bigr)
			\frac{\int_0^\sigma\cosh(2\mu)M_1M_2\dd\mu}{\int_0^\sigma M_1M_2\dd\mu}\\
			&>\frac{d^2}{2}\bigl(E_2(r)-E_1(r)\bigr)
			>\frac{d^2}{2}\bigl(E_2(r)-E_1(r)\bigr)\cos(2\theta).
		\end{aligned}
		\]
		Since $\varTheta_1\varTheta_2>0$, \eqref{eq:angular-wronskian} now gives $W_2'(\theta)<0$ for $0<\theta<\pi/2$. Using $\varTheta_1'(0)=\varTheta_2'(0)=0$ from \eqref{eq:factor-endpoint-conditions}, we obtain
		\begin{align*}
			W_2(0)&=\varTheta_1(0)\varTheta_2'(0)-\varTheta_1'(0)\varTheta_2(0)=0,\\
			W_2(\theta)&=W_2(0)+\int_0^\theta W_2'(t)\dd t<0,\\
			\left(\frac{\varTheta_2}{\varTheta_1}\right)'
			&=\frac{\varTheta_2'\varTheta_1-\varTheta_2\varTheta_1'}{\varTheta_1^2}
			=\frac{W_2}{\varTheta_1^2}<0 .
		\end{align*}
		
		For $i=3$, we first determine the signs at $\theta=0$. Positivity in $(0,\pi/2)$ and continuity give $\varTheta_1(0)\ge0$. If $\varTheta_1(0)=0$, then $\varTheta_1'(0)=0$ by \eqref{eq:factor-endpoint-conditions}. Uniqueness for the linear initial value problem in \eqref{eq:separated-system} would give $\varTheta_1\equiv0$, contradicting positivity~\cite{TeschlODE}. Thus $\varTheta_1(0)>0$.
		
		Similarly, $\varTheta_3(0)=0$ by \eqref{eq:factor-endpoint-conditions}. Since $\varTheta_3$ is positive immediately to the right of $0$, $\varTheta_3'(0)\ge0$. If $\varTheta_3'(0)=0$, the same uniqueness theorem would give $\varTheta_3\equiv0$, again contradicting positivity~\cite{TeschlODE}. Hence $\varTheta_3'(0)>0$. Substituting the angular boundary conditions from \eqref{eq:factor-endpoint-conditions} into the definition of $W_3$ now gives
		\begin{align*}
			W_3(0)
			&=\varTheta_1(0)\varTheta_3'(0)-\varTheta_1'(0)\varTheta_3(0)\\
			&=\varTheta_1(0)\varTheta_3'(0)-0\cdot0>0,\\
			W_3(\pi/2)
			&=\varTheta_1(\pi/2)\varTheta_3'(\pi/2)-\varTheta_1'(\pi/2)\varTheta_3(\pi/2)\\
			&=\varTheta_1(\pi/2)\cdot0-0\cdot\varTheta_3(\pi/2)=0.
		\end{align*}
		By \eqref{eq:half-ellipse-gap}, $E_3(r)>E_1(r)$. Write
		\[
		\begin{aligned}
			\tilde{a}(\theta)&\coloneqq\tfrac{d^2}{2}\bigl(E_3(r)-E_1(r)\bigr)\cos(2\theta)
			-\bigl(\gamma_3(r)-\gamma_1(r)\bigr),\\
			\tilde{a}'(\theta)&=-d^2\bigl(E_3(r)-E_1(r)\bigr)\sin(2\theta)<0 .
		\end{aligned}
		\]
		By \eqref{eq:angular-wronskian}, $W_3'(\theta)=\tilde{a}(\theta)\varTheta_1(\theta)\varTheta_3(\theta)$. Fix $\theta\in(0,\pi/2)$ and distinguish two cases.
		If $\tilde{a}(\theta)\ge0$, strict decrease of $\tilde{a}$ gives
		\[
		0\le t\le\theta\quad\Longrightarrow\quad
		\tilde{a}(t)\ge \tilde{a}(\theta)\ge0.
		\]
		Therefore,
		\[
		W_3(\theta)
		=W_3(0)+\int_0^\theta W_3'(t)\dd t
		=W_3(0)+\int_0^\theta \tilde{a}(t)\varTheta_1(t)\varTheta_3(t)\dd t
		\ge W_3(0)>0.
		\]
		If $\tilde{a}(\theta)<0$, strict decrease of $\tilde{a}$ gives
		\[
		\theta\le t\le\pi/2\quad\Longrightarrow\quad
		\tilde{a}(t)\le \tilde{a}(\theta)<0.
		\]
		Since $W_3(\pi/2)=0$ and $\varTheta_1(t)\varTheta_3(t)>0$ for $\theta<t<\pi/2$,
		\[
		W_3(\theta)=-\int_\theta^{\pi/2}W_3'(t)\dd t
		=-\int_\theta^{\pi/2}\tilde{a}(t)\varTheta_1(t)\varTheta_3(t)\dd t>0 .
		\]
		Thus $W_3(\theta)>0$ in both cases. The quotient rule gives
		\[
		\left(\frac{\varTheta_3}{\varTheta_1}\right)'
		=\frac{\varTheta_1\varTheta_3'-\varTheta_1'\varTheta_3}{\varTheta_1^2}
		=\frac{W_3}{\varTheta_1^2}>0.
		\]
		
		To apply Lemma~\ref{lem:chebyshev}, set $f(\theta)\coloneqq\cos^2\theta$ and $\rho_i(\theta)\coloneqq(\varTheta_i(\theta)/\varTheta_1(\theta))^2$ for $i=2,3$. Since both angular quotients are positive on $(0,\pi/2)$, the derivative signs just proved give
		\[
		\rho_2'(\theta)
		=2\frac{\varTheta_2}{\varTheta_1}
		\left(\frac{\varTheta_2}{\varTheta_1}\right)'<0,\qquad
		\rho_3'(\theta)
		=2\frac{\varTheta_3}{\varTheta_1}
		\left(\frac{\varTheta_3}{\varTheta_1}\right)'>0.
		\]
		Also $f'(\theta)=-\sin(2\theta)<0$ on $(0,\pi/2)$. With $H_r$ as in \eqref{eq:moments}, define
		\[
		Z_i\coloneqq\int_0^{\pi/2}\frac{\varTheta_i(\theta)^2}{H_r(\theta)^2}\,d\theta
		\quad(i\in\{1,2,3\}),\qquad
		d\nu(\theta)\coloneqq
		\frac{\varTheta_1(\theta)^2}{Z_1H_r(\theta)^2}\,d\theta.
		\]
		The probability measure $\nu$ has positive density on $(0,\pi/2)$. For $i=2,3$,
		\[
		\int_{(0,\pi/2)}\rho_i\,\dd\nu(\theta)
		=\frac{1}{Z_1}\int_0^{\pi/2}
		\frac{\varTheta_i^2}{\varTheta_1^2}\frac{\varTheta_1^2}{H_r^2}\,\dd\theta
		=\frac{Z_i}{Z_1}<\infty .
		\]
		Since $0\le f\le1$ and $0\le f\rho_i\le\rho_i$, we have $f,\rho_i,f\rho_i\in L^1\bigl((0,\pi/2),\nu\bigr)$. The functions $f$ and $\rho_2$ are strictly decreasing, while $\rho_3$ is strictly increasing. Lemma~\ref{lem:chebyshev} therefore gives
		\[
		\operatorname{Cov}_{\nu}(f,\rho_2)>0,\qquad
		\operatorname{Cov}_{\nu}(f,\rho_3)<0 .
		\]
		
		It remains to express these covariances in terms of the angular moments. By \eqref{eq:moments},
		\[
		\begin{aligned}
			\int_{(0,\pi/2)}f\,\dd\nu(\theta)
			&=\frac{1}{Z_1}\int_0^{\pi/2}
			\frac{\cos^2\theta\,\varTheta_1^2}{H_r^2}\,\dd\theta
			=\varUpsilon_1(r),\\
			\int_{(0,\pi/2)}f\rho_i\,\dd\nu(\theta)
			&=\frac{1}{Z_1}\int_0^{\pi/2}
			\frac{\cos^2\theta\,\varTheta_i^2}{H_r^2}\,\dd\theta
			=\frac{Z_i}{Z_1}\varUpsilon_i(r),\qquad i=2,3 .
		\end{aligned}
		\]
		By the definition of covariance in Lemma~\ref{lem:chebyshev}, for $i=2,3$ we obtain
		\begin{align*}
			\operatorname{Cov}_{\nu}(f,\rho_i)
			&=\int_{(0,\pi/2)} f(\theta)\rho_i(\theta)\,\dd\nu(\theta)\\
			&\quad-\left(\int_{(0,\pi/2)}f(\theta)\,\dd\nu(\theta)\right)
			\left(\int_{(0,\pi/2)}\rho_i(\theta)\,\dd\nu(\theta)\right)\\
			&=\frac{Z_i}{Z_1}\varUpsilon_i(r)-\varUpsilon_1(r)\frac{Z_i}{Z_1}\\
			&=\frac{Z_i}{Z_1}\bigl(\varUpsilon_i(r)-\varUpsilon_1(r)\bigr).
		\end{align*}
		Since $Z_i/Z_1>0$, the two covariance signs give
		\[
		\varUpsilon_2(r)-\varUpsilon_1(r)>0,\qquad
		\varUpsilon_3(r)-\varUpsilon_1(r)<0.
		\]
		Hence $\varUpsilon_2(r)>\varUpsilon_1(r)>\varUpsilon_3(r)$, as claimed in \eqref{eq:moment-order}.
	\end{proof}
	
	\begin{proof}[Proof of Lemma~\ref{lem:log-derivative-order}]
		By \eqref{eq:moment-order} in Lemma~\ref{lem:moment-order}, $\varUpsilon_2(r)>\varUpsilon_1(r)>\varUpsilon_3(r)$. Multiplication by $-2/r<0$ reverses both inequalities. The result follows from \eqref{eq:log-energy}.
	\end{proof}
	
	\paperappendix{Results from the literature}\label{sec:literature}
	\begin{lemma}[Finite orthogonal sums {\cite{Teschl}}]\label{lem:teschl-sum}
		For each $j$ in a finite set $\mathcal J$, let $\mathcal H_j$ be a Hilbert space and $T_j$ a self-adjoint operator on $\mathcal H_j$. Set $\mathcal H\coloneqq\bigoplus_{j\in\mathcal J}\mathcal H_j$ and $T\coloneqq\bigoplus_{j\in\mathcal J}T_j$ on $\mathcal H$. Then
		\[
		\spec(T)=\bigcup_{j\in\mathcal J}\spec(T_j).
		\]
	\end{lemma}
	
	\begin{lemma}[Elliptic-membrane oscillation theorem {\cite{Neves}}]\label{lem:neves-modes}
		For $\alpha>0$, consider the angular and radial equations
		\begin{equation}\label{eq:neves-angular-radial}
			\begin{aligned}
				-\vartheta''(\theta)+2\beta\cos(2\theta)\,\vartheta(\theta)&=\gamma\vartheta(\theta),
				&&0<\theta<\pi/2,\\
				-m''(\mu)-2\beta\cosh(2\mu)\,m(\mu)&=-\gamma m(\mu),
				&&0<\mu<\alpha .
			\end{aligned}
		\end{equation}
		Impose $m(\alpha)=0$. At the angular endpoints $0$ and $\pi/2$, respectively, choose homogeneous Neumann--Neumann, Neumann--Dirichlet, or Dirichlet--Neumann conditions. Impose on $m$ at $\mu=0$ the same condition as on $\vartheta$ at $\theta=0$. For each of these three choices there is a unique pair $(\beta,\gamma)\in(0,\infty)\times\mathbb R$ admitting solutions with $\vartheta>0$ on $(0,\pi/2)$ and $m>0$ on $(0,\alpha)$.
	\end{lemma}
	
	\begin{lemma}[Analytic perturbation and the Hellmann--Feynman formula {\cite{Kato}}]\label{lem:kato}
		Let $U\subset\mathbb C$ be an open neighborhood of $t_*\in\mathbb R$. For each $z\in U$, let $\intervalform_z$ be a closed sectorial sesquilinear form on a complex Hilbert space $\mathcal H$ with common dense form domain $\mathcal V$. Assume that $z\mapsto\intervalform_z[v,v]$ is holomorphic on $U$ for every $v\in\mathcal V$ and that $\intervalform_t$ is symmetric for real $t\in U$. Write $\mathscr L_t$ for the associated self-adjoint operator. If $\lambda_*$ is a simple isolated eigenvalue of $\mathscr L_{t_*}$, there exist open intervals $J_*\ni t_*$ and $I_*\ni\lambda_*$ and a real-analytic function $e:J_*\to I_*$ such that
		\[
		e(t_*)=\lambda_*,\qquad
		\spec(\mathscr L_t)\cap I_*=\{e(t)\}
		\qquad(t\in J_*).
		\]
		For any eigenfunction $u_*$ of $\mathscr L_{t_*}$ at $\lambda_*$ with $\|u_*\|_{\mathcal H}=1$,
		\[
		e'(t_*)=\left.\frac{d}{dt}\intervalform_t[u_*,u_*]\right|_{t=t_*}.
		\]
	\end{lemma}
	
	\begin{lemma}[Strict covariance inequality for monotone functions {\cite{Jakubowski}}]\label{lem:chebyshev}
		Let $\nu$ be a probability measure with positive density almost everywhere on an interval $I\subset\mathbb R$. Suppose $f:I\to\mathbb R$ is strictly decreasing, $\rho:I\to\mathbb R$ is strictly monotone, and $f,\rho,f\rho\in L^1(I,\nu)$. Their covariance
		\[
		\operatorname{Cov}_\nu(f,\rho)\coloneqq
		\int_I f(t)\rho(t)\,\dd\nu(t)
		-\left(\int_I f(t)\,\dd\nu(t)\right)\left(\int_I \rho(t)\,\dd\nu(t)\right)
		\]
		satisfies
		\[
		\begin{aligned}
			\operatorname{Cov}_\nu(f,\rho)&>0 &&\text{if $\rho$ is strictly decreasing},\\
			\operatorname{Cov}_\nu(f,\rho)&<0 &&\text{if $\rho$ is strictly increasing}.
		\end{aligned}
		\]
	\end{lemma}
	
	\begin{lemma}[Rellich commutator identity {\cite{HassellTao}}]\label{lem:rellich}
		Let $\varOmega\subset\mathbb R^m$ be a bounded domain with smooth boundary and outward unit normal $n$. Let $u$ be a real eigenfunction of the Dirichlet Laplacian on $\varOmega$. For any $V\in C^\infty(\overline{\varOmega},\mathbb R^m)$, define $\mathscr T_V g\coloneqq V\cdot\nabla g$. With $[A,B]\coloneqq AB-BA$, one has
		\begin{equation}\label{eq:rellich-comm}
			\int_{\varOmega}u[-\Delta,\mathscr T_V]u\,\dd x
			=\int_{\partial\varOmega}(V\cdot n)(\partial_nu)^2\,\dd S(p).
		\end{equation}
	\end{lemma}
	
	\begin{lemma}[Reflection symmetry of the Dirichlet ground state {\cite{Damascelli,LevitinMangoubiPolterovich}}]\label{lem:ground-reflection}
		Let $G\subset\mathbb R^2$ be a bounded convex domain invariant under reflection $s_L$ across a line $L$. If $w$ is its positive $L^2(G)$-normalized first Dirichlet eigenfunction and $n_L$ is a unit normal to $L$, then
		\[
		w\circ s_L=w\quad\text{in }G,\qquad
		\partial_{n_L} w=0\quad\text{on }G\cap L .
		\]
	\end{lemma}
	
	\section*{Acknowledgement}
	The research of X. Liu is supported by the National Natural Science Foundation of China under grant 12371430.
	
	\section*{Declarations}
	\noindent\textbf{Conflict of interest.} The authors declare that there are no conflicts of interest.
	
	\medskip
	\noindent\textbf{Data availability.} This article has no associated data.
	
	\medskip
	\noindent\textbf{Disclosure of AI assistance.} During the writing of this manuscript, the authors used Kimi K3.1 Pro by Moonshot AI to assist with language polishing and checking calculations. The authors take full responsibility for all proofs, as well as the accuracy, originality, and integrity of the entire paper.
	
	\end{document}